%% file: euler_cip.tex
\pdfoutput=1
\documentclass[11pt,a4paper]{article}
\usepackage[T1]{fontenc}
\usepackage[utf8]{inputenc}
\usepackage[margin=26mm]{geometry}
\usepackage{amsmath,amssymb,amsthm,mathtools,bm}
\usepackage{newtxtext,newtxmath}
\usepackage{microtype,graphicx,booktabs,array,tabularx}
\usepackage[numbers,sort&compress]{natbib}
\usepackage{xcolor}
\usepackage{caption,subcaption}
\usepackage[section]{placeins}
\usepackage{flafter}
\usepackage{enumitem}
\usepackage{fancyhdr}
\usepackage[colorlinks=true,linkcolor=blue!45!black,citecolor=blue!45!black,urlcolor=blue!45!black]{hyperref}
\hypersetup{pdftitle={Continuous finite elements for compressible Euler flow: high-order dispersion control and augmented subgrid viscosity},pdfauthor={Erik Burman}}
\numberwithin{equation}{section}
\newtheorem{proposition}{Proposition}[section]

\theoremstyle{remark}
\newtheorem{remark}[proposition]{Remark}

\newcommand{\jump}[1]{[\![#1]\!]}

\title{Continuous finite elements for compressible Euler flow:\\ high-order dispersion control and augmented subgrid viscosity}
\author{Erik Burman\thanks{Department of Mathematics, University College London, London WC1E 6BT, United Kingdom. Email: \texttt{e.burman@ucl.ac.uk}.}}
\date{}
\begin{document}
\maketitle
\begin{abstract}
We present a continuous finite element method for the compressible Euler equations in which two stabilisation mechanisms act on the same nodal state. A continuous interior penalty (CIP) on the gradient jumps of the high-order approximation controls dispersion in smooth regions, with a degree-dependent coefficient informed by dispersion analysis. A nonlinear graph viscosity on a low-order subgrid, whose vertices are the high-order nodes, captures shocks: a power-law gradient-jump sensor with a compression gate concentrates it at sharp features, and the penalty is reduced where the viscosity is active. The formulation admits arbitrary polynomial degree. On quadrilaterals and hexahedra, including curved elements, we use Gauss--Lobatto--Legendre collocation with an entropy-conservative two-point flux; with the penalty, the dispersion error of the lumped mass is secondary. Formulated in entropy variables, the penalty gives a global semidiscrete entropy inequality. On triangles we use Gaussian quadrature and consistent mass. Robustness is obtained without limiting or repair of the solution: a Runge--Kutta step that produces an inadmissible density or pressure at a node or quadrature point is repeated with the viscosity augmented on a local patch, which is subcycled on quadrilaterals. The augmentation only increases the viscosity coefficients, which remain nonnegative, so conservation and the entropy dissipation of the viscous term are retained. The numerical assessment uses one fixed parameter set for each element family, degrees one to four on quadrilaterals, curvilinear quadratic elements in three dimensions and triangles of degree one to three. It includes a test that isolates dispersion pollution from a remote discontinuity and calculations with up to $3.6\times10^7$ unknowns. Accuracy and computing time are compared with the continuous and discontinuous Galerkin options of the production code \texttt{ryujin}.
\end{abstract}

\input{sections/introduction}
\input{sections/previous_work}
\input{sections/method}

\input{sections/numerics}
\input{sections/benchmark}
\input{sections/conclusion}

\appendix
\input{sections/appendix}

\section*{Statements and Declarations}

\begin{itemize}
\item \textbf{Funding.} Erik Burman was supported in part by the Engineering and Physical
Sciences Research Council (EPSRC), grant EP/X042650/1.
\item \textbf{Competing interests.} The author has no competing interests to declare that are
relevant to the content of this article.
\item \textbf{Data availability.} No external data were used. The computed data supporting the
findings of this study, including the reference solutions for the step and the cylinder and the
timing records, are available from the author on reasonable request.
\item \textbf{Code availability.} The code implementing the proposed method, with the scripts for all
numerical tests, is available from the author on request. The comparison code \texttt{ryujin}~\cite{MaierKronbichler2021} is open source.
\item \textbf{Use of artificial intelligence and computational tools.} A first draft of the
manuscript and of the numerical code was prepared with OpenAI's Codex, using the model GPT-6 Astra. During the subsequent
preparation and revision, the author used Anthropic's Claude, through Claude Code, for language
editing, organisation of the presentation, \LaTeX{} drafting, mathematical and algebraic checks,
and assistance with numerical code, the running of the computational experiments, and the
verification of code, results and the reported data. The solvers of the proposed method are
written in C++17, compiled with Apple clang at optimisation level \texttt{-O3} without fast-math
optimisations or floating-point contraction, multithreaded with the C++ standard thread library,
and called from Python through \texttt{ctypes}. Python, using NumPy, SciPy and Matplotlib, was
used for pre- and post-processing, error evaluation, independent verification and figure
preparation. The comparison runs used \texttt{ryujin} 2.5.0 built against deal.II 9.7.0 and
p4est 2.8.7. The author takes full responsibility for the content of the manuscript, including
the review and verification of AI-assisted material.
\end{itemize}

\setlength{\bibsep}{3pt plus 1pt minus 1pt}
\renewcommand{\bibfont}{\small\interlinepenalty=10000}
\bibliographystyle{elsarticle-num}
\bibliography{references}
\end{document}

%% file: sections/introduction.tex
\section{Introduction}\label{sec:introduction}

The approximation of compressible flow requires control of two rather different numerical effects. Across shocks, a discretisation must introduce sufficient dissipation to select the physically relevant solution and prevent the formation of large oscillations. In smooth regions, it must propagate acoustic, vortical and entropic disturbances accurately. Accurate propagation also requires control of dispersion. Small dispersive disturbances emitted near a shock can propagate into a smooth part of the flow in which the nonlinear viscosity is nearly inactive. Their amplitude may be small while their effect on local convergence is substantial.

In this work we develop a continuous finite element method that assigns these two tasks to different stabilisation mechanisms. Continuous interior penalty (CIP) acts on the high-order approximation through jumps of its normal derivative across macro-element faces. A nonlinear viscosity acts on a piecewise low-order representation on a subgrid whose vertices are the high-order degrees of freedom. The high-order space determines the approximation and the convective operator. The subgrid supplies short-range dissipative couplings and a local smoothness indicator. The two contributions are coupled by reducing CIP where the nonlinear viscosity is active. A compression-dependent modification of the indicator reduces dissipation at density and pressure troughs associated with expansion and vortical motion.

The method brings together several developments in stabilised finite elements: the continuous interior penalty as a dispersion control for high-order approximations of transport, a gradient-jump nonlinear viscosity whose decay in smooth regions is controlled by a power law, and the modification of their combination near discontinuities. Section~\ref{sec:previous} reviews these works and places the method in the wider literature.

The nonlinear viscosity is driven by a normalised measure of local variation raised to a positive power. Let $P_k$ denote polynomials of total degree at most $k$ on simplices and
$Q_k$ polynomials of degree at most $k$ in each coordinate on tensor-product
reference cells. The low-order couplings are formed on a refined
piecewise $P_1$ or $Q_1$ representation, while the transported solution
remains in the high-order space.

The separation of the approximation and dissipation scales has two practical consequences. First, the graph on which viscosity acts has local nearest-neighbour connections even when the macro-element degree is increased. Second, the sensor is calibrated on subcell slopes while the solution evolves in the high-order space. The subgrid refines the macro mesh, and nodal interpolation transfers the solution between the two spaces.

Unlike invariant-domain preserving methods based on convex limiting, the present approach does not limit the high-order solution. It concentrates on controlling dispersion and reducing artificial dissipation through two complementary stabilisations.

Keeping the viscosity small is in tension with robustness. In our experience no single a priori design of the viscosity keeps every stage admissible in every flow without also adding dissipation where it is not needed. The failures we observed were rare and local: the re-entrant corner of the forward-facing step, the near-vacuum wake behind a bluff body at an impulsive start, and the centre of a strong rarefaction.
The construction of the artificial viscosity therefore has two components. First, the nonlinear coefficient is designed so that the solution in the smooth part converges at the optimal rate also in the presence of shocks. This design does not exclude rare violations of positivity at nodes or quadrature points.
Second, a stage that produces an inadmissible density or pressure at a node or quadrature point is rejected, and the step is repeated from the previous state with the graph viscosity augmented on a patch around the failure, the AV patch. Each further failure widens the patch and increases the viscosity, and the augmentation decays once no low state remains nearby. Conservation and the entropy dissipation of the graph viscosity are retained. The local increase of the viscosity leads to a global tightening of the CFL. On quadrilateral meshes we counter this by subcycling the AV patch with the shorter steps the augmented viscosity requires, so that a larger time step is kept elsewhere. A run in which no stage fails is identical to a run of the default method.

On quadrilateral and hexahedral meshes, interpolation and quadrature at Gauss--Lobatto--Legendre (GLL) points give a positive diagonal mass matrix. Mass lumping is known to introduce dispersion errors that can degrade accuracy, and the consistent mass is therefore often preferred. We observe in this work that the dispersion from lumping the mass is secondary, provided the nonlinear viscosity and the CIP are well tuned to work together. Indeed, it is the omission of CIP that lets secondary oscillations pollute the smooth region and destroy convergence, as we show in Section~\ref{sec:localtest}. The CIP coefficient depends on the polynomial degree and is informed by dispersion analysis. We combine the collocation with a two-point entropy-conservative flux, realised at high order through summation by parts and flux differencing. Curved elements require compatible metric terms, which in three dimensions are constructed in discrete curl form. To obtain a dissipative entropy contribution from the penalty, we also formulate CIP in interpolated entropy variables, weighted by the inverse entropy Hessian. This modification retains the constant-state linearisation and componentwise conservation of the conserved-variable penalty, and yields the global semidiscrete entropy inequality of Proposition~\ref{prop:entropy-cip} for admissible states on periodic GLL meshes.

Gaussian integration supplies an alternative for both the time derivative and the convective term. Such formulations are also motivated by the observation that entropy production by the artificial viscosity can control the consistency defects that arise when the entropy test function is replaced by its finite element approximation. We consider this approach for triangular Lagrange elements. The cost of an explicit stage then includes application of the inverse consistent mass matrix. We compare direct and iterative solvers, with diagonally preconditioned Chebyshev iteration as the baseline. 

Explicit Runge--Kutta integration completes the method. A third-order strong-stability-preserving (SSP) scheme is used in all our computations, with forward Euler substeps only on the AV patches of quadrilateral meshes. 

Our numerical study has two parts, both with one fixed method and one set of method parameters for each element family (Table~\ref{tab:methodparameters}). We first assess the method itself, using degrees one to four on quadrilateral elements in two dimensions, degrees one to three on consistent-mass triangular elements, and curvilinear quadratic elements in three dimensions. A test with a vortex separated from a Riemann problem isolates dispersion pollution and the role of the penalty. A step calculation with 20 million scalar unknowns supplies reference fields for refinement studies, and cylinder calculations with $3.6\times10^7$ unknowns test curved boundaries at scale. We then compare the method with \texttt{ryujin} 2.5.0, a production finite element solver with an efficient invariant-domain preserving implementation, in its continuous and discontinuous Galerkin options. We assess efficiency through solution quality and elapsed solution time.

The contributions of the paper are the following.
\begin{enumerate}[label=(\roman*),leftmargin=*,itemsep=1pt,topsep=2pt]
\item A stabilised continuous finite element method for the compressible Euler equations in which a high-order CIP dispersion control and a low-order gradient-jump subgrid viscosity with power-law decay act on the same nodal state and are coupled through the viscosity indicator. The formulation admits arbitrary polynomial degree on quadrilaterals, hexahedra and triangles.
\item An entropy-variable CIP penalty for the collocated formulation, which retains conservation and the linearisation of the standard penalty and yields a global semidiscrete entropy inequality.
\item A local redesign of the viscosity that makes the method robust without limiting or repair of the solution: a rejected step is repeated with the viscosity augmented on a patch, which is subcycled on quadrilaterals. Conservation and the entropy dissipation of the graph viscosity are retained.
\item A numerical assessment with one fixed parameter set per element family, including a test that isolates dispersion pollution from a remote discontinuity, reference calculations with up to $3.6\times10^7$ unknowns, and a comparison of accuracy and elapsed time with an established invariant-domain preserving solver.
\end{enumerate}
The analysis is restricted to the semidiscrete entropy inequality. Positivity at nodes and quadrature points holds for every accepted step because it is the acceptance criterion, but we do not prove that the augmentation always produces an admissible step; it did so in every calculation reported here. Convergence and efficiency are established numerically. Section~\ref{sec:viscredesign} reports where the augmentation is activated in these calculations, how this depends on the time step, and how subcycling of the AV patch keeps the larger time step elsewhere.

The remainder of the paper is organised as follows. Section~\ref{sec:previous} reviews previous work. Section~\ref{sec:method} defines the spaces, convective forms and stabilisations and discusses their basic properties and implementation. Section~\ref{sec:numerics} presents the numerical assessment of the method. Section~\ref{sec:ryujin} compares it with other methods. Section~\ref{sec:conclusion} gives the conclusions.

%% file: sections/previous_work.tex
\section{Previous work}\label{sec:previous}

\subsection{Works on which the method is built}

\paragraph{Linear stabilisation}
Penalising the jump of the gradient across element faces goes back to
Douglas and Dupont~\cite{DouglasDupont1976}, who introduced it for elliptic
and parabolic problems. Burman and Hansbo~\cite{BurmanHansbo2004} analysed
the method for convection--diffusion--reaction problems in the limit of vanishing diffusion, and
Burman and Ern~\cite{BurmanErn2007} developed the corresponding continuous
interior penalty $hp$ framework, where $h$ denotes mesh size and $p$
polynomial degree in the conventional $hp$ terminology. The penalty is
consistent on sufficiently smooth functions, symmetric in its last two
arguments, and compatible with explicit time integration. Burman, Ern and
Fern\'andez~\cite{BEF2010} established stability and error estimates for
second- and third-order Runge--Kutta schemes combined with symmetric
stabilisation of first-order linear systems. Weighted estimates for
transient transport~\cite{Burman2022} describe how CIP restricts the
propagation of numerical error into regions where the exact solution is
smooth. This is the dispersion control on which the present method relies.
Moura et al.~\cite{Moura2022} investigated gradient-jump penalties in
spectral/$hp$ approximations, including their dispersion and dissipation
properties and their use in under-resolved simulations of incompressible turbulent flows.

\paragraph{Nonlinear viscosity}
The nonlinear contribution follows the one-dimensional gradient-jump viscosity of
Burman~\cite{Burman2007BIT}. A normalised measure of local variation is
raised to a positive power, which controls the decay of the viscosity in
smooth regions: increasing the exponent reduces dissipation where the
indicator lies strictly between zero and one. Burman and Hansbo~\cite{BurmanHansbo2004} and Burman and Ern~\cite{BurmanErn2005} showed that
nonlinear diffusion acting on tangential derivatives along mesh edges yields a discrete maximum
principle in any space dimension; the diffusion is oriented along the edges to avoid acute-type
conditions on the mesh. Barrenechea, Burman and Karakatsani~\cite{BBK2017} generalised the switch
of~\cite{Burman2007BIT} to edge-based nonlinear diffusion in several dimensions and related
it to algebraic flux correction. Our switch applies the one-dimensional indicator along lines
of the subgrid. On triangular subgrids the collinear slopes are obtained by the opposite-ray
construction of Burman~\cite{Burman2015Upwind}, so the switch vanishes on affine functions on
general meshes. The unswitched graph coefficients are
those of the first-order invariant-domain preserving method of Guermond and
Popov~\cite{GP2016}, with the maximal wave-speed estimate
of~\cite{GPWave2016}. The use of an affine subgrid for shock-capturing
viscosity has an antecedent in Szepessy's work on streamline diffusion and
conservation laws~\cite{Szepessy1989}.

\paragraph{Combining the two}
Burman~\cite{Burman2023} studied the interaction of linear and nonlinear
stabilisation, including the need to modify their combination near
discontinuities, and demonstrated its relevance to compressible Euler flow.
The cutoff of the penalty in the present method follows this work. The local
analysis of Burman and Heimann~\cite{BurmanHeimann2026} subsequently
established localisation estimates for a combined stabilisation of the
linear transport equation. These results motivate the present design and its
computational assessment for the nonlinear Euler equations.

\paragraph{Entropy-conservative collocation}
The collocated convective operator uses the two-point entropy-conservative
flux of Chandrashekar~\cite{Chandrashekar2013}, which is also kinetic-energy
preserving. It rests on Tadmor's framework for entropy-conservative
fluxes~\cite{Tadmor1987} and on the high-order summation-by-parts
realisation of this framework through flux differencing by Fisher and
Carpenter~\cite{FisherCarpenter2013}. On curved hexahedra, the discrete metric
identities are obtained with the curl construction of Kopriva~\cite{Kopriva2006}.
The entropy variables used to formulate the penalty are a classical tool in
compressible-flow finite elements~\cite{HughesFrancaMallet1986}.

\paragraph{Mass matrix and time integration}
On triangles we solve the consistent-mass system. Maier and
Kronbichler~\cite{MaierKronbichler2021} instead use a two-term approximation of the
inverse mass matrix in their efficient implementation of an
invariant-domain preserving scheme.
Time integration uses the third-order strong-stability-preserving
Runge--Kutta scheme of Shu and Osher~\cite{ShuOsher1988}. Its combination with symmetric stabilisation is analysed for linear first-order systems in~\cite{BEF2010}, recalled above.

\subsection{Related approaches}

\paragraph{Artificial viscosity and stabilised finite elements}
Artificial viscosity for shocks goes back to von Neumann and
Richtmyer~\cite{vonNeumannRichtmyer1950}. Jameson, Schmidt and
Turkel~\cite{JST1981,Jameson1994} combined central convection with
sensor-controlled second- and fourth-difference dissipation. In finite
elements, streamline upwind Petrov--Galerkin
stabilisation~\cite{BrooksHughes1982} was complemented by
discontinuity-capturing operators~\cite{HughesMallet1986}, and Johnson,
Szepessy and Hansbo~\cite{JohnsonSzepessyHansbo1990} proved convergence of
shock-capturing streamline diffusion methods for scalar conservation laws
(see also~\cite{Szepessy1989,Szepessy1991}). Hansbo~\cite{Hansbo1993}
developed explicit streamline diffusion methods for the Euler equations in
conservation variables. The entropy-viscosity method of Guermond, Pasquetti
and Popov~\cite{GuermondPasquettiPopov2011} determines the nonlinear
viscosity from an entropy residual. For
discontinuous Galerkin methods, Persson and Peraire~\cite{PerssonPeraire2006}
introduced artificial viscosity controlled by a sensor on the decay of the
modal coefficients within each element.

\paragraph{Flux correction and invariant-domain preservation}
Flux-corrected transport~\cite{Zalesak1979} and its finite element
realisation~\cite{KuzminTurek2002} blend a low-order bound-preserving
scheme with a high-order one through limited antidiffusive fluxes. Guermond
and Popov~\cite{GP2016} constructed first-order invariant-domain preserving
approximations of hyperbolic systems using graph viscosity. Second-order
constructions were developed for scalar equations~\cite{GNPY2014} and for
the Euler equations using convex limiting~\cite{GNPT2018}, and methods beyond
second order are considered in~\cite{GNP2024}. Kuzmin~\cite{Kuzmin2020}
introduced monolithic convex limiting for continuous finite elements.
Efficient parallel implementations of convex limiting are described by Maier
and Kronbichler~\cite{MaierKronbichler2021} for continuous and by
Kronbichler, Maier and Tomas~\cite{KronbichlerMaierTomas2025} for
discontinuous elements, both in the open-source code \texttt{ryujin}. For high-order discontinuous Galerkin methods, Zhang
and Shu~\cite{ZhangShu2010} obtained positivity of density and pressure by a
scaling limiter under a time-step restriction. These methods provide an
important reference for robustness; the present approach does not limit the solution.

\paragraph{A posteriori detection}
The multi-dimensional optimal order detection (MOOD) method of Clain, Diot
and Lou\-b\`ere~\cite{ClainDiotLoubere2011} computes an unlimited high-order
candidate solution, checks it for admissibility, and recomputes the
offending cells at lower order. Dumbser, Zanotti, Lou\-b\`ere and
Diot~\cite{Dumbser2014} applied this a posteriori approach to discontinuous
Galerkin methods with a subcell finite volume scheme. The present method
also detects inadmissible stages a posteriori and repeats the step. Instead
of switching to another scheme, it increases the nonnegative coefficients of
the graph viscosity, already part of the method, on the AV patch.

\paragraph{Entropy stability}
Tadmor~\cite{Tadmor2003} surveyed entropy stability for difference
approximations, and Ismail and Roe~\cite{IsmailRoe2009} derived affordable
entropy-consistent fluxes for the Euler equations. Summation-by-parts
operators extended entropy conservation and stability to high order: Fisher
and Carpenter~\cite{FisherCarpenter2013} for finite differences, Carpenter
et al.~\cite{Carpenter2014} for spectral collocation, and Gassner, Winters
and Kopriva~\cite{GassnerWintersKopriva2016} for split-form nodal
discontinuous Galerkin methods. Hennemann et al.~\cite{Hennemann2021}
constructed entropy-stable shock capturing by blending high-order
discontinuous Galerkin spectral-element and low-order subcell operators on
common GLL nodes, including curved hexahedral meshes. Relaxation Runge--Kutta
methods~\cite{Ranocha2020} carry semidiscrete entropy statements to the fully
discrete level. For continuous and residual-based schemes,
Abgrall~\cite{Abgrall2018} gave a general framework for satisfying additional
conservation relations, including entropy conservation and dissipation. For
scalar conservation laws, Kuzmin and Quezada de Luna~\cite{KuzminQuezada2020}
studied the entropy contributions of linear high-order continuous Galerkin
stabilisation and their compensation by nonlinear dissipation. Related routes
to low-dissipation finite element schemes include the weighted essentially
non-oscillatory (WENO) stabilisation of Vedral, Rupp and Kuzmin~\cite{VRK2025}
and limiter-based entropy stabilisation as studied by Kuzmin, Hajduk and
Rupp~\cite{KHR2022}. The present continuous formulation instead combines a
macro-face gradient-jump penalty with an additive subgrid graph viscosity.

\paragraph{Dispersion and stability of continuous elements}
The choice of interpolation nodes, quadrature, stabilisation and time
integrator affects both efficiency and stability. Michel et
al.~\cite{Michel2021} analysed their interaction for continuous finite
elements in one dimension, with an extension to triangular meshes
in~\cite{Michel2023}. Together with the analysis of Moura et
al.~\cite{Moura2022}, these works inform our choice of the degree-dependent
penalty coefficient.

%% file: sections/method.tex
\section{A two-level continuous finite element method}
\label{sec:method}

\subsection{The Euler equations and finite element spaces}
Let $\Omega\subset\mathbb R^d$ be the spatial domain in dimension $d=2,3$,
with position $x$ and time $t$. Write the conservative state as
$U=(\rho,m,E)^\top$, where $\rho$ is density, $m$ momentum density and
$E$ total energy per unit volume. The velocity is $u=m/\rho$ and the
pressure is $p=(\gamma-1)(E-|m|^2/(2\rho))$, with ratio of specific heats
$\gamma=1.4$ in the computations. We use the Euclidean inner product and
norm for vectors, and componentwise contraction for tensor inner products.
The Euler equations are
\begin{equation}
 \partial_tU+\nabla\cdot F(U)=0,\qquad
 F_\ell(U)=(m_\ell,\,u_\ell m+p e_\ell,\,(E+p)u_\ell)^\top .
 \label{eq:euler}
\end{equation}
Here $F=(F_1,\ldots,F_d)$ is the Euler flux, $e_\ell$ is the $\ell$th
coordinate unit vector, and $\ell=1,\ldots,d$. The divergence acts on each
conserved component. The sound speed is $c=\sqrt{\gamma p/\rho}$.
The admissible set is $\mathcal A=\{U:\rho>0,\ p(U)>0\}$.
The specific entropy $s=\log p-\gamma\log\rho$ defines the convex mathematical
entropy $\eta=-\rho s/(\gamma-1)$ and entropy flux $q_\ell=u_\ell\eta$.

Let $\mathcal T_h$ be a conforming macro-element mesh with maximum element
diameter $h$. For each element $K$, the geometry map
$\Phi_K:\widehat K\to K$ maps the reference cell $\widehat K$ to $K$.
Tensor-product reference cells are $[-1,1]^d$.
We use the scalar space
\begin{equation}
 V_h^k=\{v\in C^0(\overline\Omega):v|_K\circ\Phi_K\in
 \mathcal P_k(\widehat K)\},\qquad X_h=(V_h^k)^{d+2},
 \label{eq:space}
\end{equation}
where $\mathcal P_k=\mathbb Q_k$ on quadrilaterals and hexahedra and
$\mathcal P_k=\mathbb P_k$ on triangles. We reserve $k$ for polynomial degree
and $p$ for pressure. Tensor-product elements use the $(k+1)$ GLL points in
each reference direction. The triangular implementation uses equispaced
barycentric nodes. Denote the assembled nodal basis by $\{\varphi_i\}_{i=1}^{N_h}$,
with interpolation nodes $x_i$ and spatial node count $N_h$.

Connecting adjacent interpolation nodes defines a submesh
$\mathcal T_h^{\rm sub}$, with $k^d$ tensor-product subcells or $k^2$
subtriangles per macro-element in two dimensions. Let $W_h$ be the continuous
piecewise $Q_1$ or $P_1$ space on this subdivision, with nodal basis
$\{\psi_i\}$. The transfer used by the method is
\begin{equation}
 \Pi_{\rm sub}v_h=\sum_i v_h(x_i)\psi_i.
 \label{eq:transfer}
\end{equation}
The transfer acts componentwise on vector fields, and the two representations share their nodal coefficients. On curved elements the low-order designation refers to the
reference subcells and the inherited geometry map.

This construction separates the roles of the two discretisations. Transport
and dispersion control act on the high-order macro-element field. Nonlinear
dissipation acts on nearest-neighbour differences of its low-order nodal
representation. Its length scale is the subcell spacing, following the subgrid-viscosity principle in~\cite{Szepessy1989}. Both mechanisms act on the same high-order degrees of freedom.

\subsection{Variational formulation}
Let $m_h$ denote the chosen mass bilinear form and $a_h$ the convective form.
The forms $s_h$ and $d_h$ below supply CIP and artificial viscosity,
respectively. The semidiscrete approximation $U_h(t)\in X_h$ satisfies,
for every test function $V_h\in X_h$,
\begin{equation}
 m_h(\partial_tU_h,V_h)+a_h(U_h,V_h)
 +s_h(U_h,U_h,V_h)
 +d_h(U_h,\Pi_{\rm sub}U_h,\Pi_{\rm sub}V_h)=0.
 \label{eq:method}
\end{equation}
Write $(A,B)_K=\int_K A\cdot B\,dx$ for the componentwise $L^2$
inner product. A subscript $Q$ denotes its quadrature approximation.
The same notation on a face denotes surface quadrature, as does
$\langle\cdot,\cdot\rangle_{\partial\Omega,Q}$ on the boundary.
Let $n$ be the outward boundary unit normal, $U^{\rm ext}$ the
exterior state prescribed by the boundary condition, and $\widehat F_n$
the numerical normal flux. The quadrature-based weak convective form is
\begin{equation}
 a_h^{\rm G}(U_h,V_h)=
 -\sum_K (F(U_h),\nabla V_h)_{K,Q}
 +\langle\widehat F_n(U_h,U^{\rm ext}),V_h\rangle_{\partial\Omega,Q}.
 \label{eq:weakconvection}
\end{equation}
Continuity cancels the interior face contributions in this form. The boundary flux imposes inflow,
outflow and slip-wall data. Gaussian rules provide the consistent-mass
variant. Nonlinear Euler fluxes are evaluated at their quadrature points.

On tensor-product elements we instead use the collocated split form
described below. Let $\mathcal N(K)=\{0,\ldots,k\}^d$ index the local GLL
nodes $\widehat x_a$, with tensor-product reference weights $\omega_a$.
Set $x_a=\Phi_K(\widehat x_a)$ and $J_K=\det D\Phi_K$. With
$U_i=U_h(x_i)$ and $V_i=V_h(x_i)$, the mass form and assembled nodal
weights $M_i$ are
\begin{equation}
 m_h(U_h,V_h)=\sum_K\sum_{a\in\mathcal N(K)}
   \omega_a J_K(\widehat x_a)U_h(x_a)\cdot V_h(x_a)
 =\sum_i M_i U_i\cdot V_i,
 \label{eq:gllmass}
\end{equation}
with $M_i>0$ provided the mapped Jacobians are positive at the quadrature
nodes. This gives a diagonal mass matrix. On triangles we use
$m_h(U,V)=(U,V)_\Omega$ with sufficiently accurate quadrature and solve the
resulting consistent-mass system at each stage.

\subsection{Entropy-conservative collocated convection}
For states $U_L,U_R\in\mathcal A$, write $\overline a=(a_L+a_R)/2$,
$a^{\ln}=(a_R-a_L)/(\log a_R-\log a_L)$ for positive scalar $a$,
with $a^{\ln}=a_L$ when $a_L=a_R$, and $\beta=\rho/(2p)$.
Vector arithmetic means are componentwise. Chandrashekar's symmetric two-point flux~\cite{Chandrashekar2013} in the direction
of a unit vector $n$ has density, momentum and energy components
$F^{\rm EC}(U_L,U_R)\cdot n=(f_\rho,f_m,f_E)^\top$, given by
\begin{align}
 f_\rho&=\rho^{\ln}\,\overline u\cdot n,
 &p^*&=\frac{\overline\rho}{2\overline\beta},\nonumber\\
 f_m&=f_\rho\overline u+p^*n,
 &f_E&=f_\rho\left(\frac{1}{2(\gamma-1)\beta^{\ln}}
 -\frac12\overline{|u|^2}+|\overline u|^2\right)
 +p^*\overline u\cdot n .
 \label{eq:ecflux}
\end{align}
Logarithmic means are evaluated by a series expansion near equal states~\cite{IsmailRoe2009}.
Let $\widehat\ell_b$ be the one-dimensional Lagrange basis on the GLL
nodes $\widehat x_a$, with weights $\widehat\omega_a$ and $a,b=0,\ldots,k$.
Define the differentiation and weight matrices by
$D_{ab}=\widehat\ell_b'(\widehat x_a)$ and
$W=\operatorname{diag}(\widehat\omega_a)$. The identity
$WD+D^\top W=\operatorname{diag}(-1,0,\ldots,0,1)$ yields the
summation-by-parts structure. Write a local tensor index as
$a=(a_1,\ldots,a_d)$, and let
$a(\ell\leftarrow b)$ replace its $\ell$th entry by $b$.
The local nodal state is $U_{K,a}=U_h(\Phi_K(\widehat x_a))$.
The metric cofactor is $G_K^\ell=J_K\nabla\xi_\ell$, where $\xi_\ell$
is the $\ell$th component of $\Phi_K^{-1}$. Following the high-order
entropy-stable flux-differencing framework of Fisher and Carpenter~\cite{FisherCarpenter2013},
the negative convective contribution to the local strong volume residual is
\begin{equation}
 R_{K,a}^{\rm vol}=-\omega_a\sum_{\ell=1}^d\sum_{b=0}^k
 2D_{a_\ell b}\,
 F^{\rm EC}(U_{K,a},U_{K,a(\ell\leftarrow b)})\cdot
 \frac{G_{K,a}^{\ell}+G_{K,a(\ell\leftarrow b)}^{\ell}}2.
 \label{eq:split}
\end{equation}
The subscript $a$ on $G_K^\ell$ denotes nodal evaluation.
The corresponding boundary correction replaces the physical boundary flux
by $\widehat F_n$. Assembly cancels matching interior boundary contributions.
In three dimensions the metric cofactors are constructed in a discrete
curl form~\cite{Kopriva2006} so that the discrete metric identities hold. This is required
for free-stream preservation on curved grids.
The two-dimensional curved solver uses isoparametric $Q_2$ elements. Its $Q_1$ version splits each
$Q_2$ element into four bilinear elements on the same nodes, so that the boundary is approximated by
a polygon, and evaluates all terms, including the CIP term, at the $2\times2$ GLL nodes. On uniform
rectangles it reproduces the Cartesian $Q_1$ residual to rounding.

We denote the assembled split convective form, including the boundary
correction, by $a_h^{\rm EC}$. This convective operator supplies the entropy cancellation used in the semidiscrete analysis below.

\subsection{Macro-element continuous interior penalty}
Let $\mathcal F_h^i$ be the interior macro-element faces, with unit normal
$n_F$ fixed on each face and local normal mesh scale $h_F$.
For the two adjacent elements $K^+$ and $K^-$, define
$\jump{\partial_{n_F}w}_F=(\nabla w|_{K^+}-\nabla w|_{K^-})n_F$.
Let $Z\in X_h$ be the state at which coefficients are evaluated and
$U,V\in X_h$ the trial and test fields. Following the CIP construction~\cite{BurmanHansbo2004,BurmanErn2007}, we take
\begin{equation}
 s_h(Z,U,V)=\sum_{F\in\mathcal F_h^i}h_F^2
 \left(\lambda_F(Z)\,\Gamma_F(Z)
 \jump{\partial_{n_F}U},\jump{\partial_{n_F}V}\right)_{F,Q},
 \quad \lambda_F=|u\cdot n_F|+c.
 \label{eq:cip}
\end{equation}
The face wave speed $\lambda_F$ is evaluated from $Z$.
Let $\gamma_k$ be the dimensionless baseline penalty parameter and $A_F$
the maximum viscosity switch $a_{ij}$ from~\eqref{eq:sensor} in the adjacent
face patch. In the Cartesian implementation this patch is the pair of
face-normal GLL lines at the quadrature point; the triangular and curved
hexahedral implementations use adjacent-element maxima. The cutoff is linear and complementary to the viscosity,
\begin{equation}
 \Gamma_F(Z)=\gamma_k\bigl(1-A_F(Z)\bigr).
 \label{eq:cipcut}
\end{equation}
Since $0\leq A_F\leq1$, this coefficient is nonnegative and retains
CIP until the graph viscosity is fully activated. It combines the two
stabilisation mechanisms following~\cite{Burman2023}. With vanishing
switch the coefficient is $\gamma_k$, while fully activated subgrid
viscosity with $A_F=1$ removes the CIP coupling across the discontinuity.

The degree scaling $\gamma_k=0.8/(k+1)^4$, motivated by~\cite{Moura2022}, is used on quadrilaterals for $k=2,3,4$,
and $Q_1$ uses $\gamma_1=0.01$. The triangular solver uses
$\gamma_k=1.2/(k+1)^4$ for all $k$, $1.5$ times the quadrilateral scaling, with its normal
mesh-length convention. The actual values are given in Table~\ref{tab:methodparameters}.
\subsection{Nonlinear subgrid dissipation}
Let $\mathcal E_h^{\rm sub}$ be the undirected subgrid edge set.
For low-order vector fields $w,z\in(W_h)^{d+2}$, with nodal values $w_i,z_i$,
define the graph form using a switch $a_{ij}\in[0,1]$ and an unswitched
coefficient $d_{ij}^{L}$:
\begin{equation}
 d_h(Z,w,z)=\sum_{\{i,j\}\in\mathcal E_h^{\rm sub}}
 d_{ij}(Z)(w_j-w_i)\cdot(z_j-z_i),\qquad
 d_{ij}=a_{ij}\,d_{ij}^{L}\geq0.
 \label{eq:graph}
\end{equation}
The unswitched coefficient $d_{ij}^{L}$ is a geometric coupling magnitude
times an estimate of the maximal Riemann wave speed. Denote this speed estimate for states $U_i,U_j$ and direction $n$ by
$\lambda(U_i,U_j,n)$. For triangular
subcells let $c_{ij}=\int_\Omega\psi_i\nabla\psi_j\,dx$ and use
\begin{equation}
 d_{ij}^{L}=\max\{\,|c_{ij}|\lambda(U_i,U_j,c_{ij}/|c_{ij}|),
 |c_{ji}|\lambda(U_j,U_i,c_{ji}/|c_{ji}|)\,\}.
 \label{eq:graphscale}
\end{equation}
Zero geometric vectors contribute zero. The wave-speed estimate is based on the two-rarefaction
pressure construction underlying the bounds in~\cite{GPWave2016}; the implemented formulas are
given in Appendix~\ref{app:wavespeed}.

Tensor-product implementations
use GLL-weighted nearest-neighbour couplings along coordinate lines.
For a Cartesian two-dimensional macro-element of side lengths $h_x,h_y$,
the horizontal contribution
is $h_y\widehat\omega_b/4$ and the vertical contribution is
$h_x\widehat\omega_a/4$, assembled over adjacent macro-elements.
These GLL-weighted coefficients define the low-order subgrid graph form through \eqref{eq:transfer}.

The switch is the one-dimensional slope-jump indicator of~\cite{Burman2007BIT}, applied along subgrid lines. It uses density and pressure slopes along a subgrid line through
three sample points $(x_{i_-},x_i,x_{i_+})$. On Cartesian quadrilaterals
these are consecutive subgrid nodes. On irregular triangular subgrids,
we use the opposite-ray construction of Burman~\cite[Section~2 and
Figure~1]{Burman2015Upwind}. For a directed subgrid edge $i\to j$,
set $x_{i_+}=x_j$ and extend the ray from $x_j$ through $x_i$ to the
opposite boundary of the piecewise affine node patch around $x_i$.
The intersection defines $x_{i_-}$, where density and pressure are
evaluated by linear interpolation between the endpoints of the
intersected subgrid edge. This construction supplies collinear slopes
and preserves affine scalar fields. Where the ray leaves the domain, $w_{i_-}$ is the affine
continuation $2w_i-w_{i_+}$ with $\ell_-=\ell_+$, so the two slopes agree and the directed sensor
vanishes. We apply it within the
compression-gated subgrid viscosity, as illustrated in
Figure~\ref{fig:two-level-triangles}. For $w=\rho$ or $p$, let
$w_i=w(x_i)$ and $\ell_\pm=|x_{i_\pm}-x_i|$. Set $\bar h_i=(\ell_-+\ell_+)/2$ and
\begin{equation}
 s_-(w)=\frac{w_i-w_{i_-}}{\ell_-},\qquad
 s_+(w)=\frac{w_{i_+}-w_i}{\ell_+}.
\end{equation}
Let $h_{{\rm sub},i}$ be the local subgrid length and $\nabla_h\cdot u_i$
the nodal subgrid approximation of velocity divergence. On Cartesian
quadrilaterals, $h_{{\rm sub},i}=(h_x+h_y)/(2k)$ and the divergence is
the sum of $(\ell_-s_+(u_\ell)+\ell_+s_-(u_\ell))/(\ell_-+\ell_+)$
over coordinate lines, using the available one-sided slope at a boundary.
With $[a]_+=\max(a,0)$ for a scalar $a$, the dimensionless compression threshold $c_{\rm tol}$ defines the switch
\begin{equation}
 \theta_i=\min\left\{1,
 \frac{[-h_{{\rm sub},i}\nabla_h\cdot u_i]_+}{c_{\rm tol}c_i}\right\},
 \qquad c_{\rm tol}=0.05.
 \label{eq:compression}
\end{equation}
The trough gate is
$g_i=\max\{\theta_{i_-},\theta_i,\theta_{i_+}\}$.
Let $\sigma_{\rm tol}$ be the amplitude regularisation parameter,
$\nu_{\rm scale}\geq0$ the viscosity multiplier, and $\alpha>0$ its power.
The gated jump $J_i$, normalised indicator $\xi_i$ and local amplitude
$w_{{\rm ref},i}$ are defined by
\begin{align}
 J_i(w)&=\bar h_i\big([s_-(w)-s_+(w)]_+
                  +g_i[s_+(w)-s_-(w)]_+\big),\nonumber\\
 \xi_i(w)&=\min\left\{1,
 \frac{J_i(w)}{\bar h_i(|s_-(w)|+|s_+(w)|)
                    +\sigma_{\rm tol}w_{{\rm ref},i}}\right\},
 \qquad \sigma_{\rm tol}=0.10,\nonumber\\
 w_{{\rm ref},i}&=\tfrac14(|w_{i_-}|+2|w_i|+|w_{i_+}|),\qquad
 \xi_i=\max\{\xi_i(\rho),\xi_i(p)\},\nonumber\\
 a_{ij}&=\min\{1,\nu_{\rm scale}\max(\xi_i,\xi_j)^\alpha\}.
 \label{eq:sensor}
\end{align}
The implementation replaces $w_{{\rm ref},i}$ in the denominator by
$\max(10^{-12},w_{{\rm ref},i})$.
The directional sensors associated with the edge are used in the final
maximum.
As in~\cite{Burman2007BIT}, the power $\alpha$ controls the decay of artificial viscosity
in smooth regions. The tensor-product choices are $1.5$, $2$, $3$ and
$3.5$ for $k=1,2,3,4$. On triangles $\alpha=2$ for all degrees
(Table~\ref{tab:methodparameters}).

\begin{table}[tb]
\centering
\caption{Parameters of the method. In all rows
$\sigma_{\rm tol}=0.10$, $c_{\rm tol}=0.05$ and $\nu_{\rm scale}=1$. On quadrilaterals and
hexahedra $\gamma_k=0.01$ for $k=1$ and $0.8/(k+1)^4$ for $k\geq2$; on triangles
$\gamma_k=1.2/(k+1)^4$.}
\label{tab:methodparameters}
\small
\begin{tabular}{llrr}
\toprule
Space & Mass & $\gamma_k$ & $\alpha$\\
\midrule
$Q_1$ & GLL & 0.010000 & 1.50\\
$Q_2$ & GLL & 0.00987654 & 2.00\\
$Q_3$ & GLL & 0.003125 & 3.00\\
$Q_4$ & GLL & 0.001280 & 3.50\\
$P_1$ & Consistent & 0.075000 & 2.00\\
$P_2$ & Consistent & 0.0148148 & 2.00\\
$P_3$ & Consistent & 0.0046875 & 2.00\\
3D $Q_2$ & GLL & 0.00987654 & 2.00\\
\bottomrule
\end{tabular}
\end{table}

\input{sections/stabilisation_diagrams}

The splitting in \eqref{eq:sensor} deliberately distinguishes a crest
from a trough: only the trough contribution is compression gated.
Consequently the method reduces dissipation at smooth density and pressure
minima and in expansions, while retaining the crest response.
This matters where an expansion turns around a wall corner: an ungated sensor treats the troughs of the
expansion as crests, and the entropy it produces at the corner is carried along the wall and alters the
downstream shock reflection (Section~\ref{sec:stepfine}, Figure~\ref{fig:stepgate}).
For smooth positive fields and representative subcell spacing $h_{\rm sub}$,
$J_i=O(h_{\rm sub}^2)$ and the amplitude regularisation
gives $\xi_i=O(h_{\rm sub}^2)$, including at smooth extrema. This scaling explains how the power parameter controls dissipation in smooth regions.

\paragraph{Remark (relation to the JST scheme)}
Recall from Section~\ref{sec:previous} that the Jameson--Schmidt--Turkel (JST) method~\cite{JST1981,Jameson1994} adds
sensor-controlled second- and fourth-difference dissipation to central convection.
On a uniform one-dimensional mesh, mass-lumped $P_1$ elements with frozen
constant coefficients turn the graph viscosity and CIP into second- and
fourth-difference dissipation, respectively. The complementary
cutoff~\eqref{eq:cipcut} follows the same principle of reducing the
higher-order dissipation where the graph viscosity is active. Exact recovery
of variable-coefficient JST requires placing its coefficient inside the
test-side derivative jump. The symmetric penalty~\eqref{eq:cip} is a
related choice. In this structural sense, the present scheme generalises
the one-dimensional JST/finite-element correspondence to higher polynomial
degrees and several space dimensions, with flexibility in mesh topology
and geometry approximation through triangular, quadrilateral and curved
hexahedral elements.

\subsection{Time integration, implementation and structural properties}
We write \eqref{eq:method} as $\dot U=L(U)$, where $U$ denotes the assembled
nodal coefficient vector and $L(U)$ the residual after mass inversion.
Let $U^n$ approximate the state at $t_n$, let $\Delta t=t_{n+1}-t_n$,
and use parenthesised superscripts for intermediate stages.
The notation SSPRK$(s,r)$ specifies $s$ stages and order $r$.
All computations use SSPRK$(3,3)$,
\begin{align}
 U^{(1)}&=U^n+\Delta tL(U^n),\nonumber\\
 U^{(2)}&=\tfrac34U^n+\tfrac14[U^{(1)}+\Delta tL(U^{(1)})],\nonumber\\
 U^{n+1}&=\tfrac13U^n+\tfrac23[U^{(2)}+\Delta tL(U^{(2)})].
 \label{eq:rk3}
\end{align}
On quadrilaterals the AV patch, where the viscosity is augmented, is instead subcycled with
forward Euler steps (Section~\ref{sec:viscredesign}). The linear symmetric-stabilisation analysis~\cite{BEF2010} motivates the choice of explicit Runge--Kutta methods.

The time-step conventions depend on the implementation. Let $C_{\rm CFL}$
be the dimensionless time-step input and $\Delta t_{\max}$ the cap used
to reach the next prescribed output or final time. Write $u_{i,\ell}$
for the $\ell$th velocity component at node $i$ and $c_i$ for its sound speed.
On quadrilaterals the acoustic choice is
\begin{equation}
 \Delta t=\min\left\{\Delta t_{\max},
 \frac{C_{\rm CFL}}{(k+1)^2
 \displaystyle\max_i\left[(|u_{i,1}|+c_i)/h_x+
                         (|u_{i,2}|+c_i)/h_y\right]}\right\}.
 \label{eq:cartdt}
\end{equation}
On curved quadrilaterals the bracket is replaced by its contravariant form
$\tfrac12\sum_\ell(|u\cdot\nabla\xi_\ell|+c|\nabla\xi_\ell|)$, maximised over the element nodes, which
reduces to~\eqref{eq:cartdt} on affine cells. For the triangular and hexahedral solvers, let $\mathcal N_{\rm in}$
be the strongly imposed inflow nodes. These solvers use the maximum
unswitched graph rate $r_{\max}$:
\begin{equation}
 \Delta t=\min\{\Delta t_{\max},C_{\rm CFL}/r_{\max}\},\qquad
 r_{\max}=\max_{i\notin\mathcal N_{\rm in}}
 \frac{\sum_jd_{ij}^{L}}{\mu_i}.
 \label{eq:graphdt}
\end{equation}
Here $\mu_i=M_i$ on GLL grids, and $\mu_i=\int_\Omega\psi_i\,dx$ is the
positive subgrid lumped mass on triangles. The latter determines the
step size only. The triangular stage increment still uses the consistent
high-order mass matrix.
The experiments use the stated $C_{\rm CFL}$ with the corresponding definition, \eqref{eq:cartdt} or
\eqref{eq:graphdt}. %
A step in which a stage fails is repeated as in
Section~\ref{sec:viscredesign}.

The baseline consistent-mass inversion uses diagonally preconditioned Chebyshev
semi-iteration~\cite{GolubVarga1961} with prescribed spectral bounds. The spectrum of the diagonally preconditioned mass matrix is bounded independently of the mesh size~\cite{Wathen1987}, so the number of iterations for a given tolerance does not grow under refinement. A double-buffered implementation evaluates each iteration in one sparse matrix sweep. The spectral bounds, the iteration count and the recurrence are given in Appendix~\ref{app:chebyshev}. The mass-solver tests report the
solution accuracy alongside the cost. Strong slip conditions remove the
normal component of nodal momentum at each stage while leaving density
and total energy unchanged.

An explicit stage is performed in the following order:
\begin{enumerate}
\item Recover pressure, sound speed and velocity from the current nodal
state, then recompute the compression and slope-jump indicators.
\item Form $d_{ij}^{L}$, the switched graph coefficients and the CIP
cutoff. Assemble the convective, boundary, CIP and subgrid residuals.
At the first stage, choose $\Delta t$ from \eqref{eq:cartdt} or
\eqref{eq:graphdt}.
\item Apply the diagonal inverse mass, or solve the consistent-mass
system for the stage derivative, and form the Runge--Kutta stage combination.
\item Impose the strong boundary projection.
\item Check density and pressure at all nodes and quadrature points. If all are admissible in the
sense of Section~\ref{sec:viscredesign}, proceed to the next stage; otherwise reject the step and repeat it with the locally
increased viscosity of Section~\ref{sec:viscredesign}.
\end{enumerate}

Both stabilisation forms vanish on constant test functions, so the assembled interior residual conserves each Euler component. Moreover, for a fixed state $Z$,
$s_h(Z,U,U)\geq0$ and $d_h(Z,w,w)\geq0$. If
$v_i=\eta'(U_i)$ denotes the gradient of entropy with respect to the
conservative state, evaluated at node $i$, convexity also gives
\begin{equation}
 \sum_{\{i,j\}}d_{ij}(U)(U_j-U_i)\cdot(v_j-v_i)\geq0.
 \label{eq:graphentropy}
\end{equation}
This identifies the graph term as a source of mathematical entropy
dissipation. The entropy contraction of the conserved-variable CIP term is not signed in general. On quadrilateral and hexahedral meshes the method therefore uses the entropy-variable penalty of the following subsection, which gives a nonnegative contribution and a semidiscrete entropy inequality; triangles use the conserved-variable penalty~\eqref{eq:cip}.

All computations use the method as defined in this section. No limiter and no repair of
the solution is applied; the only safeguard is the local redesign of the viscosity in
Section~\ref{sec:viscredesign}.

\input{sections/entropy_variant}
\input{sections/entropy_discussion}
\input{sections/viscosity_redesign}

%% file: sections/stabilisation_diagrams.tex
\begin{figure}[tbp]
\centering
\includegraphics[width=\linewidth]{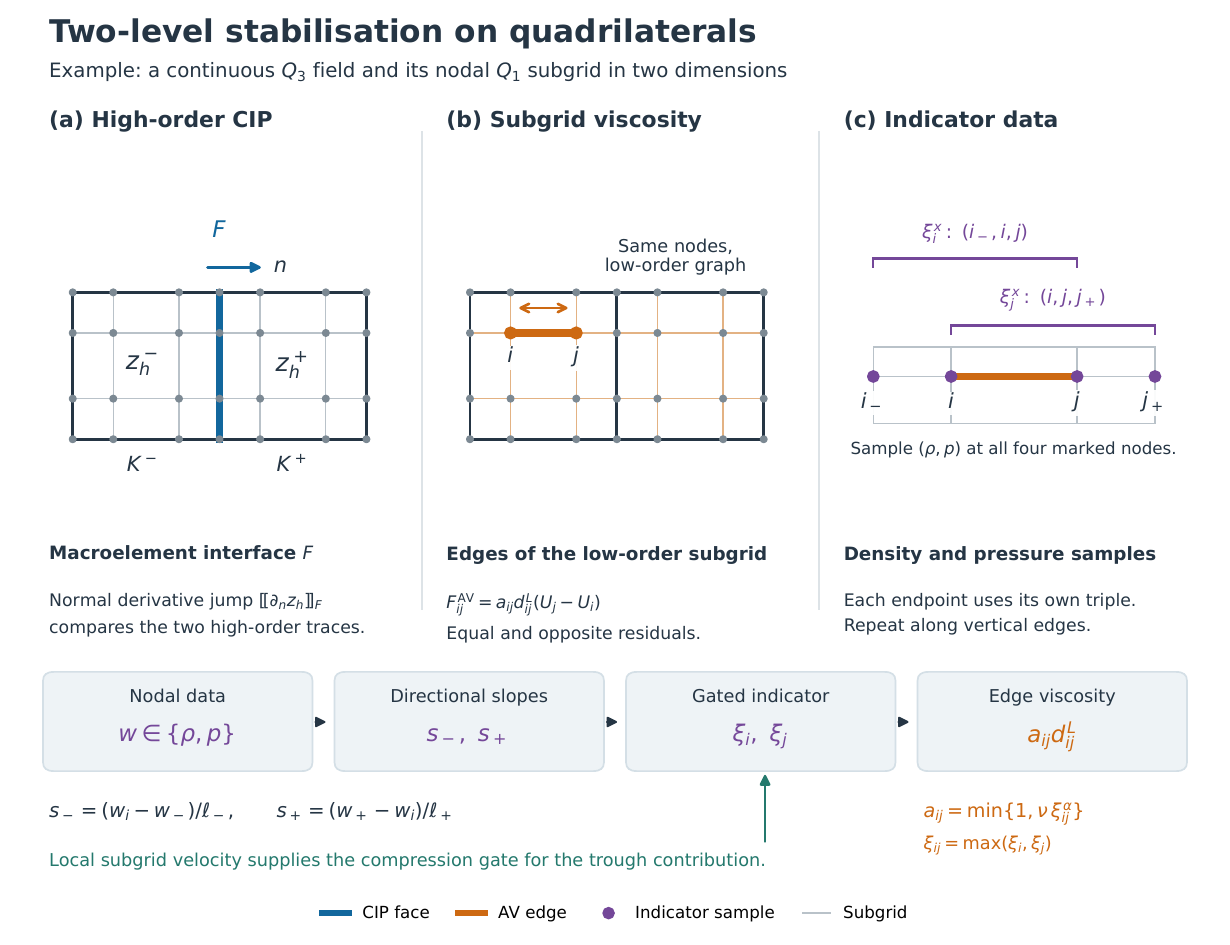}
\caption{Two-level stabilisation on quadrilaterals, illustrated with
$Q_3$ macro-elements $K^-,K^+$ and their GLL-nodal $Q_1$ subgrid.
Blue identifies the macro-element interface $F$, with unit normal $n$,
where CIP compares the high-order normal derivatives. Orange identifies
an example edge carrying conservative subgrid viscosity. The overlapping
triples $(i_-,i,j)$ and $(i,j,j_+)$ supply the horizontal directional
indicators at its endpoints, using density and pressure at the purple
nodes. Velocity on the surrounding subgrid supplies the compression
gate for the trough contribution.}
\label{fig:two-level-quads}
\end{figure}
\begin{figure}[tbp]
\centering
\includegraphics[width=\linewidth]{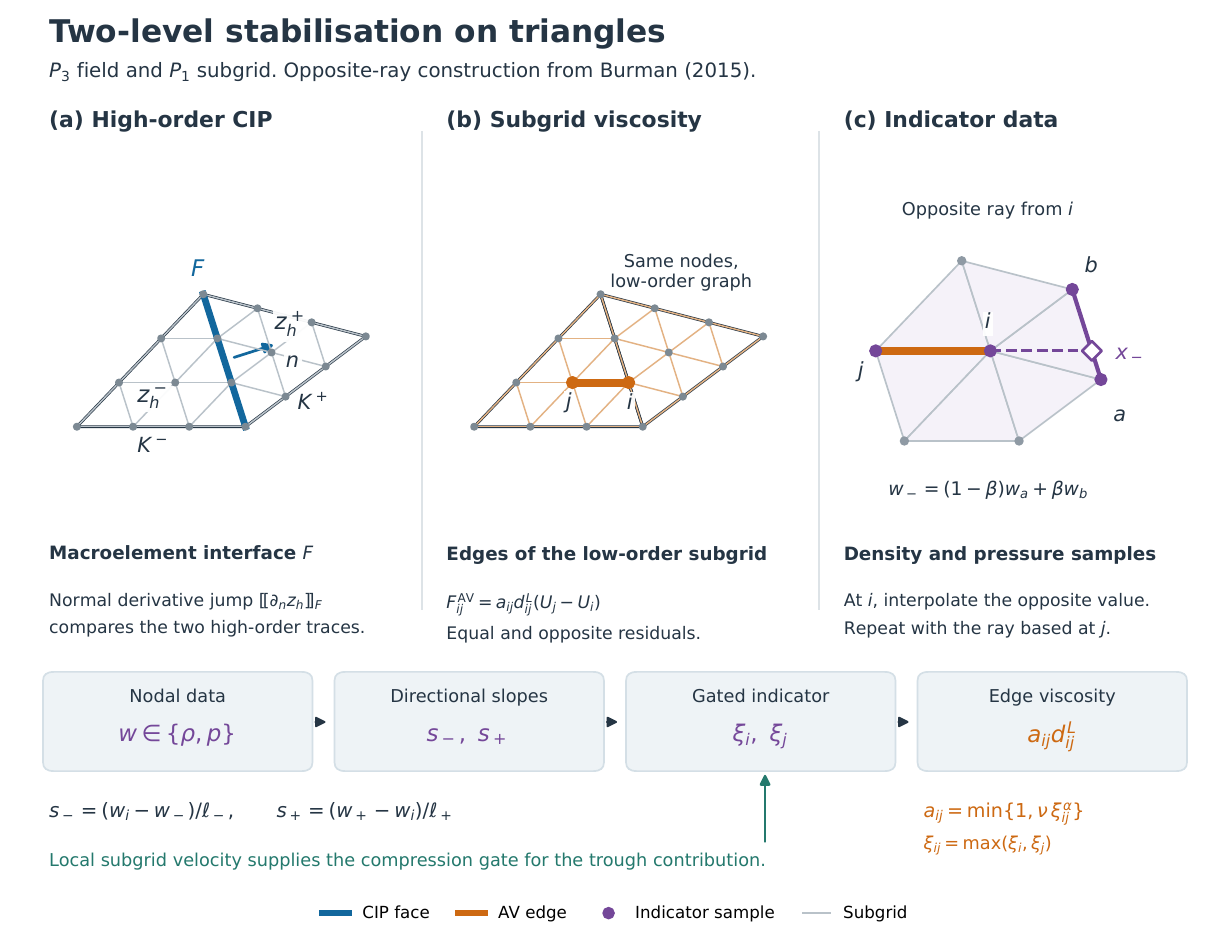}
\caption{Two-level stabilisation on triangles, illustrated with $P_3$
macro-elements and their piecewise affine subgrid. CIP acts across the
blue macro-element interface, while the graph viscosity couples nodes joined by subgrid
edges. Panel (c) shows the opposite-ray construction of Burman~\cite{Burman2015Upwind},
applied here to the triangular subgrid.
The ray from $i$ opposite to $j$ meets the edge joining $a$ and $b$ at
$x_-=(1-\beta)x_a+\beta x_b$, with $0\leq\beta\leq1$. For either
$w=\rho$ or $w=p$, linear interpolation gives
$w_-=(1-\beta)w_a+\beta w_b$. The open diamond denotes this
interpolated sample. Taking $w_+=w_j$, the distances
$\ell_-=|x_i-x_-|$ and $\ell_+=|x_j-x_i|$ define the two slopes.
Repeating the construction at $j$ supplies the second endpoint indicator.
The shaded subtriangles form the node patch around $i$.}
\label{fig:two-level-triangles}
\end{figure}

Figures~\ref{fig:two-level-quads} and~\ref{fig:two-level-triangles}
illustrate the two nodal representations and the data used by the
viscosity indicator. In the drawings, $z_h$ denotes the high-order field
penalised by CIP, with $z_h=U_h$ for~\eqref{eq:cip}. The abbreviated multiplier
$\nu$ in the figures is $\nu_{\rm scale}$ in~\eqref{eq:sensor}.

%% file: sections/entropy_variant.tex
\subsection{Entropy-variable interior penalty on tensor-product meshes}
\label{sec:entropy-cip-variant}

For the collocated formulation, the entropy sign of the interior penalty
can be enforced by a change of variables in its first jump. We use the
entropy variables~\cite{HughesFrancaMallet1986} to construct a gradient-jump penalty. Let
$v(U)=\eta'(U)$ and $H(U)=\eta''(U)$ be the gradient and Hessian of
$\eta$ with respect to $U$. For $\gamma>1$, the entropy
defined above is strictly convex on $\mathcal A$, so that $H(U)$ is
symmetric positive definite there. Its entropy variables are
\begin{equation}
 v(U)=\left(\frac{\gamma-s}{\gamma-1}-\frac{\rho|u|^2}{2p},\,
                  \frac{\rho u}{p},\,-\frac{\rho}{p}\right)^\top .
 \label{eq:entropyvariables}
\end{equation}
Let $I_h$ denote nodal interpolation into $X_h$. For admissible nodal states, define
\begin{equation}
 v_h=I_hv(U_h):=\sum_i v(U_i)\varphi_i\in X_h.
 \label{eq:entropyinterpolant}
\end{equation}
The interpolant evaluates $v$ at the admissible nodal states.

Let $x_{Fq}$ be a GLL quadrature point on an interior macro-element face,
indexed by $q$, with physical surface quadrature weight $\omega_{Fq}>0$.
Write $\lambda_{Fq}$ and $\Gamma_{Fq}$ for the wave speed and cutoff
of~\eqref{eq:cip}--\eqref{eq:cipcut} evaluated there. Define the inverse
entropy metric $B_{Fq}$ and combined penalty weight $\kappa_{Fq}$ by
\begin{equation}
 B_{Fq}=H(U_h(x_{Fq}))^{-1},\qquad
 \kappa_{Fq}=\omega_{Fq}h_F^2\lambda_{Fq}(U_h)\Gamma_{Fq}(U_h)\geq0.
 \label{eq:entropymetric}
\end{equation}
The subscript $Fq$ on a derivative jump likewise denotes evaluation at
$x_{Fq}$. The conservative state at $x_{Fq}$ is shared by the two continuous
elements, giving an unambiguous positive metric $B_{Fq}$. We replace the
penalty by
\begin{equation}
 s_h^\eta(U_h,V_h)=
 \sum_{F\in\mathcal F_h^i}\sum_q\kappa_{Fq}
 \bigl(B_{Fq}\jump{\partial_{n_F}v_h}_{Fq}\bigr)
 \cdot\jump{\partial_{n_F}V_h}_{Fq}.
 \label{eq:entropy-cip-variant}
\end{equation}
Thus the modified semidiscretisation is: find $U_h(t)\in X_h$ such that,
for every $V_h\in X_h$,
\begin{equation}
 m_h(\partial_tU_h,V_h)+a_h^{\rm EC}(U_h,V_h)
 +s_h^\eta(U_h,V_h)
 +d_h(U_h,\Pi_{\rm sub}U_h,\Pi_{\rm sub}V_h)=0.
 \label{eq:entropymethod}
\end{equation}
Here $m_h$ is the GLL form \eqref{eq:gllmass}, and $a_h^{\rm EC}$ is
the convective form assembled from \eqref{eq:split} and its boundary
correction. The graph viscosity and all its sensors are unchanged.

\begin{proposition}[Global semidiscrete entropy inequality]
\label{prop:entropy-cip}
Let $\gamma>1$, and consider \eqref{eq:entropymethod} on a fixed periodic
conforming tensor-product mesh of common degree, with matching face GLL
nodes and positive GLL masses. Assume that the convective discretisation has the GLL
summation-by-parts property and, on mapped elements, compatible discrete
volume metric identities and matching face metric traces. Assume also that every nodal state belongs to $\mathcal A$ and that the evolution is given by \eqref{eq:entropymethod}. Then the
quadrature entropy
\[
 \mathcal E_h(U_h)=\sum_iM_i\eta(U_i)
\]
satisfies
\begin{align}
 \frac{\mathrm d}{\mathrm dt}\mathcal E_h(U_h)
 &+\underbrace{\sum_{F\in\mathcal F_h^i}\sum_q\kappa_{Fq}
 \jump{\partial_{n_F}v_h}_{Fq}^{\top}B_{Fq}
 \jump{\partial_{n_F}v_h}_{Fq}}_{D_{\rm CIP}\geq0}
 \nonumber\\
 &+\underbrace{\sum_{\{i,j\}\in\mathcal E_h^{\rm sub}}
 d_{ij}(U_h)(U_j-U_i)\cdot(v_j-v_i)}_{D_{\rm visc}\geq0}=0.
 \label{eq:entropy-cip-balance}
\end{align}
In particular, $\mathcal E_h(U_h(t))\leq\mathcal E_h(U_h(0))$ while
these assumptions hold.
\end{proposition}

The proof is given in Appendix~\ref{app:entropy}, which also shows that the new penalty keeps the
interior assembly conservative and has the same constant-state linearisation as the
conserved-variable penalty~\eqref{eq:cip}.

%% file: sections/entropy_discussion.tex
\paragraph{Artificial viscosity and more general conservative-variable formulations}
A complementary entropy mechanism underlies the shock-capturing streamline-diffusion framework of Szepessy~\cite{Szepessy1989,Szepessy1991,Hansbo1993} and the high-order entropy stabilisation of~\cite{KuzminQuezada2020}, recalled in Section~\ref{sec:previous}: entropy production by
artificial viscosity can control consistency defects arising when a
nonlinear entropy test is replaced by its finite element approximation~\cite[Section~4]{Szepessy1991}.
This principle motivates the Gaussian-quadrature, consistent-mass
triangular formulation studied in Section~\ref{sec:trinum}. It permits a
wider choice of approximation spaces and integration rules than the
collocated construction. For such formulations, an entropy argument must
estimate the defects from the entropy test, quadrature and mass treatment
relative to the available artificial-viscosity dissipation.%

%% file: sections/viscosity_redesign.tex
\subsection{Robustness by local redesign of the viscosity}\label{sec:viscredesign}

The nonlinear graph viscosity~\eqref{eq:graph} has to satisfy two conflicting
requirements. It should be as small as possible, so that smooth regions keep the accuracy of
the high-order method and discontinuities are not smeared more than necessary. It should also
be large enough for every stage of every step to remain admissible. No single a priori design
meets the second requirement for all flows without giving up the first. The cases that fail are
rare and local: the re-entrant corner of the step, the near-vacuum wake behind a bluff body at
an impulsive start, or the centre of a strong rarefaction. A viscosity designed for these
situations would be too large everywhere else.

We therefore use the viscosity defined above as the default and redesign it locally, during
the computation, only where and when the default fails. The edge coefficient of~\eqref{eq:graph} becomes
\begin{equation}
  d_{ij}=m_{ij}\,(A_{ij}\,a_{ij}+b_{ij})\,d_{ij}^{L},\qquad
  A_{ij}=\max(A_i,A_j)\geq1,\quad b_{ij}=\max(b_i,b_j)\geq0,
  \label{eq:bumpedvisc}
\end{equation}
where $A$ and $b$ are nodal fields with $A\equiv1$ and $b\equiv0$ until a stage fails.
On quadrilaterals and hexahedra $m_{ij}=1$. On triangles the default viscosity carries the
gated multiplier
\begin{equation}
  m_{ij}=1+\min\Bigl\{1,\Bigl[\frac{a_{ij}-a_{\rm lo}}{a_{\rm hi}-a_{\rm lo}}\Bigr]_+\Bigr\},
  \qquad a_{\rm lo}=0.02,\quad a_{\rm hi}=0.1,
  \label{eq:trivisc}
\end{equation}
which equals one outside shocks and doubles the viscosity where the switch is large. We call
the viscosity on edges with $A_{ij}>1$ or $b_{ij}>0$ the augmented viscosity (AV), and the set
of nodes with $A_i>1$ or $b_i>0$ the AV patch. On triangular edges with augmented viscosity, $m_{ij}=2$. The factor $m_{ij}$ improves the
stability on triangular meshes: the increased viscosity absorbs most of the oscillations
generated by the consistent mass matrix, which is not monotone.
The CIP cutoff~\eqref{eq:cipcut} follows the redesigned viscosity: where the viscosity is augmented,
$A_F$ is the maximum of $\min\{1,A_{ij}a_{ij}+b_{ij}\}$ over the face patch, so the penalty is
reduced by the same coefficient as the viscosity is raised and vanishes where
$A_{ij}a_{ij}+b_{ij}\geq1$. Outside the AV patch the cutoff is unchanged.

After every Runge--Kutta stage and the strong boundary projection, density and pressure are
checked at every node and every quadrature point; on the collocated quadrilateral and hexahedral
grids these are the same points. A value is admissible if it is positive on quadrilaterals and
hexahedra and larger than $10^{-8}$ on triangles. If a value is not admissible, the step is rejected and repeated
from $U^n$; we call this an event. Let $X$ be the set of violating nodes and centres of elements with violating
quadrature points, collected over the attempts of the current step. At attempt $\ell=1,2,\ldots$
the function $\varphi_\ell$ is added to $A$ and to $b$, where
\begin{equation}
 \varphi_\ell(x)=\begin{cases}1,& r\leq0,\\ \tfrac12\bigl(1+\cos(\pi r)\bigr),&0<r<1,\\
 0,& r\geq1,\end{cases}\qquad r=\frac{\operatorname{dist}(x,X)-\ell h}{h},
 \label{eq:bump}
\end{equation}
and $h$ is the macro spacing; on quadrilaterals and hexahedra it is the largest value of $|K|^{1/d}$
over the elements $K$ around the violating node, with $|K|$ the area or volume of $K$. Each failed attempt widens the patch by one element layer and raises
the viscosity again, up to eight attempts; a failure of the eighth would stop the run, which has
not occurred. After each accepted step, $A-1$ and $b$ are
multiplied by $\vartheta=0.99$ at nodes farther than two element layers from any node with
$\min(\rho,p)<0.1$, and values below $10^{-3}$ return to $A=1$, $b=0$. The extra viscosity is
thus removed once it is no longer needed, but persists while a low state remains nearby.

The augmented viscosity needs a smaller time step. Let $r_{\max}$ be the rate of~\eqref{eq:graphdt}
computed from $\overline m\max(1,A_{ij}a_{ij}+b_{ij})\,d_{ij}^{L}$, with $\overline m=1$ on
quadrilaterals and hexahedra and $\overline m=2$, the largest value of $m_{ij}$, on triangles.
On triangles and hexahedra this rate replaces the unswitched rate of~\eqref{eq:graphdt} at all
times, so the global step shrinks while the viscosity is augmented; on triangles $C_{\rm CFL}=0.3$. The rate uses
$\overline m$ rather than $m_{ij}$ because it is evaluated only at the first stage and the switch
can grow during the step; at the onset of a shock it can vanish at the first stage. No
three-dimensional calculation reported here has an event. On quadrilaterals the global step remains
the step of~\eqref{eq:cartdt}, and only the AV patch
$B=\{i:A_i>1\text{ or }b_i>0\}$ is advanced with the smaller step. The nodes of $B$ take forward Euler substeps of length at most $0.45/r_B$, with $r_B$ the rate above
over the edges of $B$, while all other nodes take the three SSP Runge--Kutta stages; a
conservation shift on the neighbouring elements makes the step change the global integrals
exactly as a Runge--Kutta step does. Appendix~\ref{app:subcycling} gives the details. The time
integration on $B$ is first order; it is used only where the viscosity is augmented, and a run in
which no stage fails takes no substeps.
The augmentation only increases the coefficients $d_{ij}\geq0$ of the graph term, which remains in
flux form, so the augmented term conserves the global integrals, and the conservation shift keeps the
subcycled step conservative.

\paragraph{Time step, violations and subcycling}
Whether a stage fails depends on the time step as well as on the flow. On quadrilaterals and
hexahedra, none of the calculations of Sections~\ref{sec:numerics} and~\ref{sec:ryujin} with CFL input at most $0.9$ activates the mechanism;
these are runs of the default method. Larger steps bring violations, and the finer the mesh, the smaller the CFL input at
which the first one appears. In an auxiliary scan of the two-dimensional cylinder to $T=1$, not
otherwise reported, it is $5$, $4$, $3$ and $0.9$ for $1.5\cdot10^5$, $6\cdot10^5$, $2.4\cdot10^6$
and $3.57\cdot10^7$ unknowns; the calculation with $3.57\cdot10^7$ unknowns reported in
Section~\ref{sec:large} runs at CFL input $4$ with subcycling. Near these thresholds
an event may depend on rounding, so the event counts of Table~\ref{tab:cflsub}, computed on an
Apple M2, differ slightly from those of the comparison runs on the M5 Pro.

Without subcycling an event is self-defeating. The rate bound $\Delta t\leq0.45/r_{\max}$ of the
edges with augmented viscosity limits the global step for as long as the viscosity is augmented,
which next to a low state can be the rest of the run, so the larger step produces the failures that
force a smaller one. Subcycling confines the short steps to the AV patch.
Table~\ref{tab:cflsub} shows the effect on the cylinder. With $2.4$ million unknowns, two events at
CFL input $3$ let the rate bound set the global step for $5\,247$ of the $5\,587$ steps, and CFL
input $4$ without subcycling is slower than CFL input $3$. With subcycling, CFL input $4$ needs only the acoustic
number of $2\,743$ global steps, while a patch of at most $600$ nodes takes $10\,722$ substeps. The
run is $4.0$ times faster than at CFL input $0.9$, for a density error of $1.023\%$ against $1.001\%$. Beyond CFL
input $4$ the events, the patches and the error grow quickly. We therefore use CFL input $4$ with
subcycling for the two-dimensional cylinder of Section~\ref{sec:large} and for the step and
cylinder comparisons of Section~\ref{sec:ryujin}.

\begin{table}[tb]
\centering\small
\caption{Two-dimensional Mach~3 cylinder, $Q_2$, to $T=1$
on four threads of an Apple M2, one calculation at a time. Error: relative $L^1$ difference of
the density at $T=1$ from a calculation with $9.5$ million unknowns at CFL input $0.9$.}
\label{tab:cflsub}
\begin{tabular}{lrrrrr}
\toprule
Setting & Events & Steps & Substeps & Time [s] & Error [\%]\\
\midrule
\multicolumn{6}{l}{$600\,000$ unknowns}\\
CFL $0.9$ & $0$ & $5\,778$ & -- & $684$ & $1.719$\\
CFL $3$ & $0$ & $1\,743$ & -- & $203$ & $1.724$\\
CFL $4$, without subcycling & $1$ & $2\,884$ & -- & $392$ & $1.722$\\
CFL $4$, with subcycling & $3$ & $1\,306$ & $5\,130$ & $169$ & $1.755$\\
\midrule
\multicolumn{6}{l}{$2.4$ million unknowns}\\
CFL $0.9$ & $0$ & $12\,164$ & -- & $6\,443$ & $1.001$\\
CFL $3$ & $2$ & $5\,587$ & -- & $3\,287$ & $1.008$\\
CFL $4$, without subcycling & $3$ & $6\,502$ & -- & $3\,754$ & $1.004$\\
CFL $4$, with subcycling & $9$ & $2\,743$ & $10\,722$ & $1\,617$ & $1.023$\\
\bottomrule
\end{tabular}
\end{table}

In the calculations reported below the mechanism is activated in the following cases:
\begin{itemize}
\item the $P_2$ and $P_3$ triangular step, always at the re-entrant corner with the narrowest patch
($135$ events in $12$ runs, Section~\ref{sec:trinum}), and the triangular near-vacuum test ($44$
events in $48$ runs);
\item the $Q_3$ step at CFL input $4$, at the re-entrant corner: one event in the first step on
every mesh and a second one at $t=0.45$ on the finest;
\item the two-dimensional $Q_2$ cylinder at CFL input $4$, with $1$, $4$ and $10$ events to $T=4$ on
$150\,000$, $600\,000$ and $2.4$ million unknowns ($Q_1$ has none);
\item the two-dimensional cylinder with $35.7$ million unknowns (CFL input $4$): $69$ events with $72$
rejected step attempts, $64$ of them during the impulsive start just behind the cylinder, where the
expansion brings the pressure down to $1.3\cdot10^{-7}p_\infty$ (Section~\ref{sec:large}).
\end{itemize}

%% file: sections/numerics.tex
\section{Numerical assessment of the method}\label{sec:numerics}
This section assesses the method of Section~\ref{sec:method} with the parameters of
Table~\ref{tab:methodparameters}: accuracy in smooth regions separated from a discontinuity, the
role of the penalty, refinement and cost on a sharp-corner step, consistent-mass triangles, and
large calculations on curved meshes. Quadrilaterals and hexahedra use the entropy-variable
penalty with the linear cutoff~\eqref{eq:cipcut}; triangles use the conserved-variable
penalty~\eqref{eq:cip} with the same cutoff. Section~\ref{sec:ryujin} compares the method with
other methods. Throughout, $T$ denotes the final observation time.
We use Cartesian coordinates $(x,y)$ or $(x,y,z)$ and, in primitive-state
tuples, use $u,v,w$ for the corresponding scalar velocity components.
The Mach number is the speed divided by the local sound speed.
For a reported field $f_h$ and reference $f_{\rm ref}$, we write the difference
$e_f=f_h-f_{\rm ref}$. On an observation domain $\mathcal O$,
$\|e_f\|_{L^q(\mathcal O)}=(\int_{\mathcal O}|e_f|^q\,dx)^{1/q}$ for
$q=1,2$, with the Euclidean norm for vector fields.
Relative errors divide this norm by $\|f_{\rm ref}\|_{L^q(\mathcal O)}$.
Sampled norms use the stated quadrature or equal-area sampling rule.
Density errors are absolute $L^2$ errors unless a relative norm is specified.
For errors $E_1,E_2$ at successive spacings $h_1>h_2$, the observed rate is
$\log(E_1/E_2)/\log(h_1/h_2)$. A spatial node carries $d+2$ scalar unknowns. All counts of total degrees of freedom below include these components. Unless stated otherwise, timings are those of the time loop on eight threads of a quiet Apple M5 Pro with 64\,GiB of memory, one calculation at a time. The fine step reference and the three-dimensional cylinder use 18 threads of the M5 Pro, and the large two-dimensional cylinder eight threads of an Apple M2 Max with 96\,GiB.

\subsection{Local accuracy in the presence of a remote discontinuity}\label{sec:localtest}
The example of \cite[Section~5.5]{Burman2023} tests whether a discontinuity can pollute an otherwise smooth part of the solution through numerical dispersion. Its smooth part is the isentropic vortex of~\cite{Shu1998}, translated by a uniform background flow. On $\Omega=(0,10)^2$, impose periodic boundary conditions and let the vortex strength be $b=0.5$ and the background $x$-velocity
$u_\infty=0.5$. With centred, periodically wrapped coordinates $X=x-5-u_\infty t$ and $Y=y-5$, let $r$ be distance from the vortex centre and $f(r)$ the
velocity-profile factor. The vortex temperature factor $T_{\rm v}$,
density $\rho_{\rm v}$, velocity $(u_{\rm v},v_{\rm v})$ and pressure
$p_{\rm v}$ are
\begin{align}
 r^2&=X^2+Y^2, & f(r)&=\frac{b}{2\pi}\exp\big((1-r^2)/2\big),\\
 T_{\rm v}&=1-\frac{(\gamma-1)b^2}{8\gamma\pi^2}\exp(1-r^2),&
 \rho_{\rm v}&=T_{\rm v}^{1/(\gamma-1)},\\
 (u_{\rm v},v_{\rm v})&=(u_\infty-fY,fX),& p_{\rm v}&=\rho_{\rm v}^{\gamma}.
\end{align}
Writing $\boldsymbol 1_A$ for the indicator of a set $A$, at $t=0$
add $0.05\,\boldsymbol{1}_{[9,10]\times[4,6]}$ to the density, retain the vortex velocity, and set the pressure equal to the modified density raised to $\gamma$. The total energy is reconstructed from these primitive variables. Evolve to $T=2$. Density errors against the unperturbed translating vortex are measured on $\Omega_{\rm s}=[5,6.5]\times[0,10]$. The translating vortex supplies the local smooth reference on this observation domain.

For $Q_k$, $k=1,\ldots,4$, a mesh with $n$ elements per coordinate direction has $N^2$ distinct periodic nodes, $N=kn$. We use the nominal nodal spacing $h_{\rm node}=10/N$ for comparisons across degrees. The individual GLL subintervals have variable lengths for $k>2$. All degrees use $N=60,120,240,480$, and $Q_1$ and $Q_2$ also $N=960$. The error is integrated elementwise with $(k+3)$ Gauss points per direction, splitting elements where the observation-domain boundary intersects them. %
In each ablation pair only the CIP coefficient is changed to zero. The CFL input is $0.8$ in~\eqref{eq:cartdt}.

\begin{table}[tb]
\centering\small
\caption{Remote-discontinuity test at $T=2$, with $240^2$ spatial nodes ($230\,400$ scalar unknowns). The rate is measured from $120^2$ nodes.}\label{tab:local2d}
\begin{tabular}{lrrrr}
\toprule
Space & $\|e_\rho\|_{L^2(\Omega_{\rm s})}$ & Rate & Steps & Time [s]\\
\midrule
$Q_1$ & $7.904\,10^{-6}$ & 2.03 & 715 & 5.73\\
$Q_2$ & $9.781\,10^{-7}$ & 3.01 & 805 & 4.38\\
$Q_3$ & $5.945\,10^{-8}$ & 3.90 & 953 & 4.64\\
$Q_4$ & $5.103\,10^{-9}$ & 7.06 & 1117 & 5.48\\
\bottomrule
\end{tabular}
\end{table}

\begin{figure}[!tb]
\centering\includegraphics[width=\linewidth]{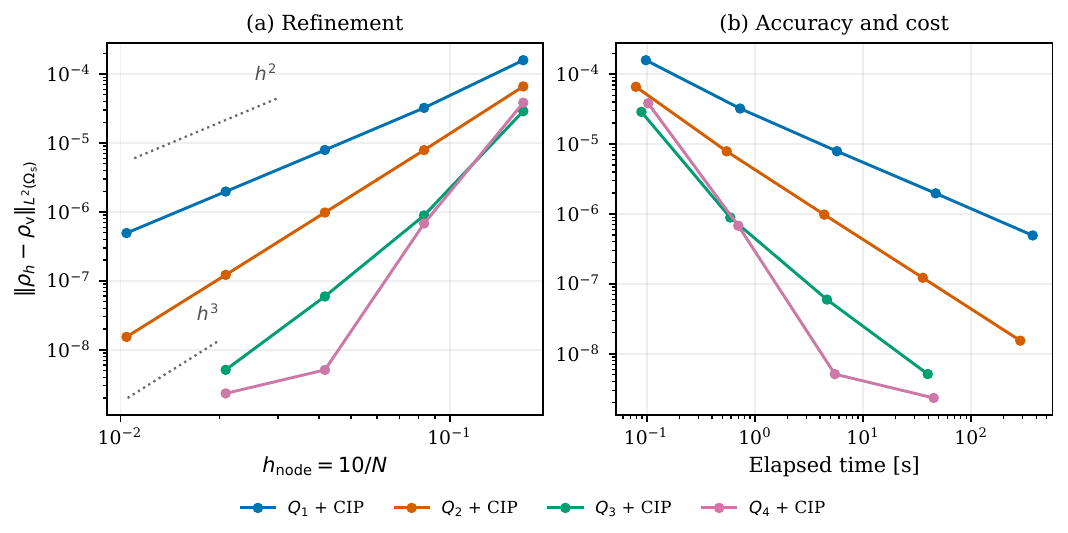}
\caption{Local density accuracy for the remote-discontinuity test: refinement at comparable nodal resolution and accuracy versus measured time-loop time. Grey dotted segments in the refinement panel show selected powers of $h_{\rm node}$ as reference slopes.}\label{fig:local2d}
\end{figure}

Table~\ref{tab:local2d} and Figure~\ref{fig:local2d} show that high polynomial degree is useful even when the global solution contains discontinuities. At $240^2$ nodes, the error decreases by more than three orders of magnitude from $Q_1$ to $Q_4$ at a similar cost. The large rate for $Q_4$ at this resolution reflects the finite refinement sequence and the local error functional. On the longer sequences, $Q_1$ and $Q_2$ converge at rates $2.00$ and $2.99$ between $N=480$ and $N=960$, where the errors are $4.93\,10^{-7}$ and $1.54\,10^{-8}$. For $Q_3$ the error at $N=480$ is $5.11\,10^{-9}$, with rate $3.54$. For $Q_4$ it is $2.33\,10^{-9}$ and the rate falls to $1.13$, because the Gaussian tail of the vortex does not vanish at the edge of the periodic cell, so the wrapped initial data have a small jump of order $10^{-6}$ across the cell boundary.

\begin{figure}[!tb]
\centering\includegraphics[width=.88\linewidth]{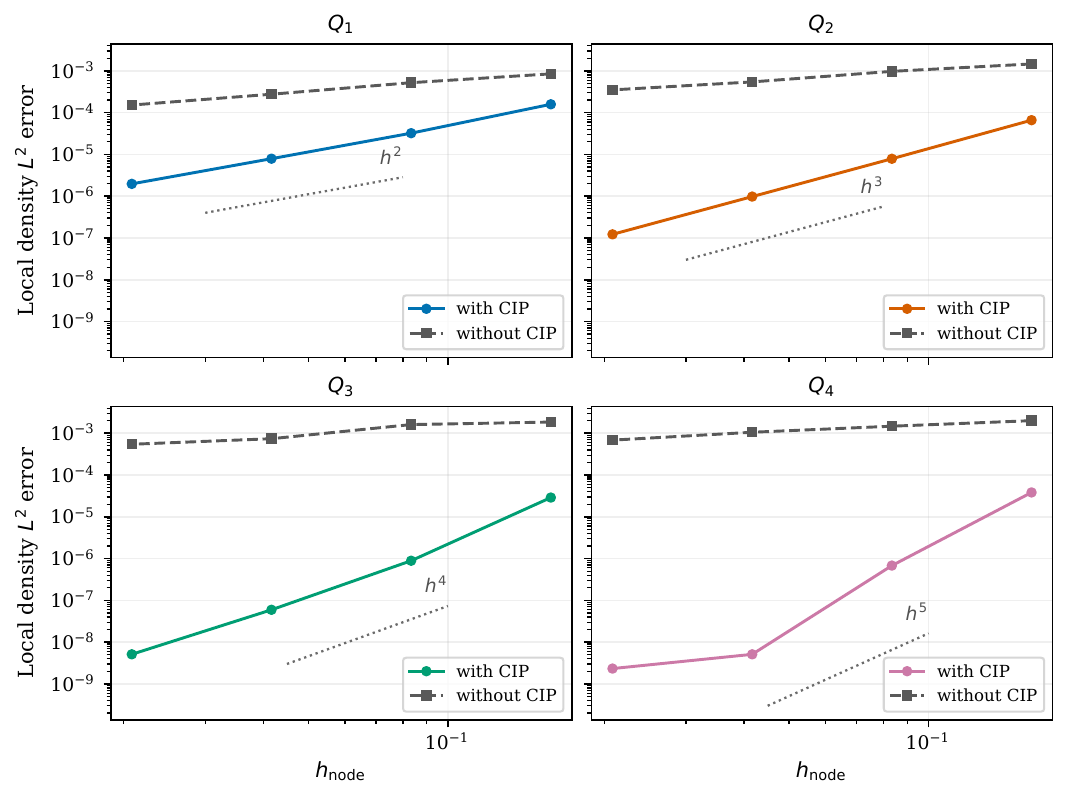}
\caption{CIP ablation with the nonlinear viscosity and all other inputs unchanged. The observation region is separated from the initial discontinuity. Grey dotted segments show the indicated powers of $h_{\rm node}$.}\label{fig:cipablation}
\end{figure}

The CIP ablation isolates the role of the penalty. With CIP removed, the local density errors at $N=480$ for $Q_1,\ldots,Q_4$ are $1.521\,10^{-4}$, $3.510\,10^{-4}$, $5.457\,10^{-4}$ and $6.855\,10^{-4}$, respectively. The rates between the last two meshes fall to $0.86$, $0.63$, $0.44$ and $0.63$ (Figure~\ref{fig:cipablation}). With CIP the errors on the same meshes are smaller by factors of $77$, $2.9\,10^{3}$, $1.1\,10^{5}$ and $2.9\,10^{5}$. The penalty adds $16$--$30\%$ to the time. The nonlinear viscosity captures the discontinuity, whereas the macro-face penalty suppresses the dispersive contamination travelling away from it. This experiment supports the intended separation of the two stabilisation mechanisms.

\FloatBarrier

\subsection{Three-dimensional local accuracy}
On $(0,10)^3$, extend the translating vortex above with axial velocity $w=0.5+f(r)$, with the unperturbed solution independent of $z$. The added axial velocity is constant on the circular streamlines of the moving vortex. The initial density increment is supported on $[9,10]\times[4,6]\times[4,6]$, so the perturbed computation is three-dimensional. Use periodic conditions, $T=2$, $Q_2$ hexahedra, exponent $2$, CFL input $0.8$, and $n^3$ macro-elements for $n=8,12,16,24,32$. Density errors are integrated over $\Omega_{\rm s}^{3D}=\Omega_{\rm s}\times[0,10]$, using five Gauss points per coordinate direction.

\begin{figure}[tb]
\centering\includegraphics[width=\linewidth]{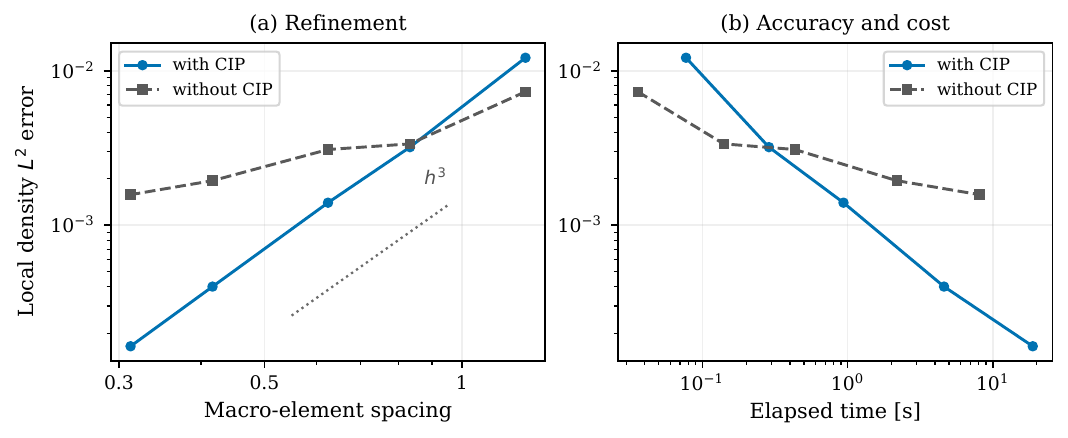}
\caption{Three-dimensional remote-discontinuity test with $Q_2$ elements: local density error on $\Omega_{\rm s}^{3D}$ against the macro-element spacing $h$ and against the time-loop time. The perturbation depends on all three coordinates. The unperturbed reference vortex is independent of $z$. The grey dotted segment shows the third-order reference $h^3$.}\label{fig:local3d}
\end{figure}

With CIP, the density errors decrease from $1.214\,10^{-2}$ to $1.646\,10^{-4}$ and the successive rates are $3.29$, $2.88$, $3.09$, $3.09$ (Figure~\ref{fig:local3d}). The finest calculation has $262\,144$ spatial nodes, $1\,310\,720$ scalar unknowns, and takes $18.87$\,s on eight threads. Without CIP, the finest error is $1.577\,10^{-3}$ and the terminal rate is $0.73$, with a runtime of $8.11$\,s. On the coarsest mesh the calculation without CIP has the smaller error; from $n=12$ the penalised calculation is more accurate, by a factor of $9.6$ at $n=32$. The penalty more than doubles the cost per step in three dimensions, and for errors below about $3\,10^{-3}$ it is the cheaper route to a given accuracy, in agreement with the two-dimensional ablation.

\FloatBarrier
\input{sections/step_fine}

\FloatBarrier

\subsection{Triangular elements and the cost of a consistent mass matrix}\label{sec:trinum}
Continuous $P_k$ elements, $k=1,2,3$, are used on split Cartesian meshes, either regular or with perturbed interior vertices, with a piecewise affine submesh and consistent mass. The mass system is solved by Chebyshev iteration to $10^{-12}$. The penalty is the conserved-variable form~\eqref{eq:cip} with the linear cutoff and the parameters of Table~\ref{tab:methodparameters}, the viscosity carries the gated multiplier~\eqref{eq:trivisc}, and the time step is~\eqref{eq:graphdt} with CFL input $0.3$ and the rate of Section~\ref{sec:viscredesign}, which uses the largest multiplier $m_{ij}=2$ on every edge; the time step is capped at $0.002$.

\begin{figure}[tb]
\centering\includegraphics[width=\linewidth]{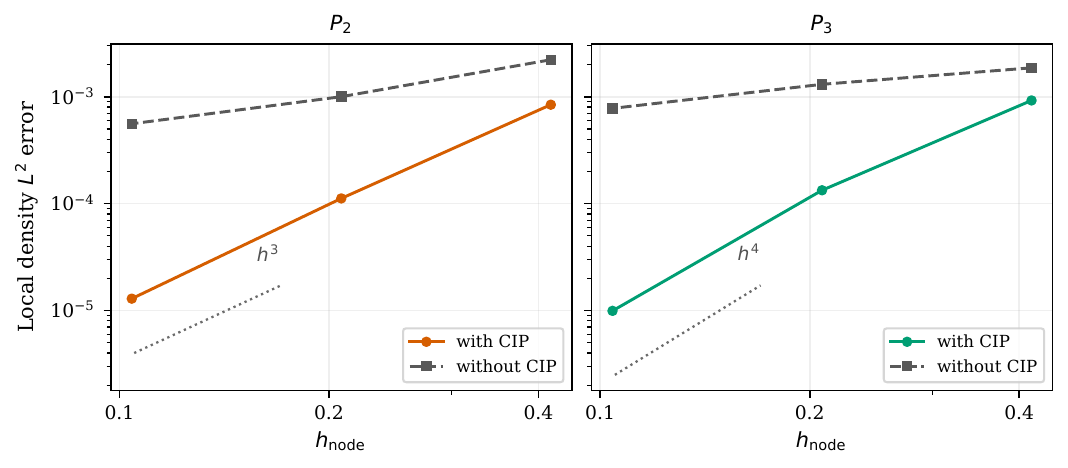}
\caption{Remote-discontinuity test on perturbed triangular meshes, consistent mass, $T=2$: local density $L^2$ error on $\Omega_{\rm s}$ with and without CIP against the nominal nodal spacing $h_{\mathrm{node}}=10/N$, $N=24,48,96$. The grey dotted segments show the reference slopes $h^{k+1}$.}\label{fig:triremote}
\end{figure}

The remote-discontinuity test of Section~\ref{sec:localtest} is run with $P_2$ and $P_3$ on perturbed meshes with $24^2$, $48^2$ and $96^2$ nodes, with a time-step cap of $0.005$ (Figure~\ref{fig:triremote}); the $P_1$ case was considered in~\cite[Section~5.5]{Burman2023}. With CIP the local density error converges at rates $3.12$ for $P_2$ and $3.75$ for $P_3$ between $48^2$ and $96^2$ nodes, reaching $1.29\cdot10^{-5}$ and $9.92\cdot10^{-6}$. Without CIP it decreases at rates between $0.5$ and $1.2$ and stays near $10^{-3}$: at $96^2$ nodes it is $5.59\cdot10^{-4}$ for $P_2$ and $7.79\cdot10^{-4}$ for $P_3$, larger by factors of $43$ and $79$. The protection by the penalty therefore persists with a consistent mass matrix and simplicial elements, as for the quadrilaterals in Figure~\ref{fig:cipablation}.

For the periodic density wave $\rho=1+0.2\sin(2\pi(x-0.5t)/10)\sin(2\pi(y-0.25t)/10)$, $u=(0.5,0.25)$, $p=1$ on $[0,10]^2$ at $T=0.5$, the density error on the regular meshes decreases at rate $2.95$ for $P_2$ and $4.23$ for $P_3$ between $48^2$ and $96^2$ nodes, reaching $9.83\cdot10^{-5}$ and $5.34\cdot10^{-6}$. None of these runs has a failed stage, so they are runs of the default method.

Table~\ref{tab:mass} isolates the mass solve with four right-hand sides. In this isolated test the diagonal-preconditioned iterative methods use a requested tolerance of
$10^{-11}$. For preconditioned conjugate gradients (PCG), this bounds
the residual norm relative to the right-hand side in the $D^{-1}$ norm,
where $D=\operatorname{diag}(M)$ and $\|z\|_{D^{-1}}=(z^\top D^{-1}z)^{1/2}$.
For Chebyshev iteration, the spectral contraction bound determines the
iteration count. Relative solution errors use the Euclidean norm of the
coefficient error divided by that of the direct solution, with all four
components included. The direct reference solution is computed with the sparse LU factorisation of SciPy~\cite{Virtanen2020SciPy}, which uses SuperLU~\cite{Li2005SuperLU}. The recorded relative solution errors against it are between $2.2\,10^{-12}$ and $5.6\,10^{-12}$. The Cholesky solver is our own up-looking sparse factorisation~\cite{Davis2006} with nested-dissection ordering~\cite{George1973} and runs on one thread, while both iterative implementations use eight threads. The timings measure the application of each solver after setup. Chebyshev iteration is the fastest of the four for $P_1$--$P_3$ and avoids the inner-product reductions of conjugate gradients.

\begin{table}[tb]
\centering\small
\caption{Consistent-mass solution at $57\,600$ nodes on the M5 Pro. Times are milliseconds for four components, the median of three timed batches after setup. $D=\operatorname{diag}(M)$. Here $\kappa(D^{-1}M)$ is the ratio $\lambda_{\max}/\lambda_{\min}$ of the Chebyshev bounds of Appendix~\ref{app:chebyshev}, that is, of Lanczos estimates of the extremal eigenvalues of the diagonally preconditioned mass matrix widened by $0.5\%$; the eigenvalue ratios themselves are $4.00$, $5.25$ and $7.01$. Parentheses in the column headings give thread counts.}\label{tab:mass}
\begin{tabular}{lrrrrr}
\toprule
Space & $\kappa(D^{-1}M)$ & Cholesky (1) & PCG (8) & Warm PCG (8) & Chebyshev (8)\\
\midrule
$P_1$ & 4.04 & 4.003 & 1.781 & 1.503 & 1.241\\
$P_2$ & 5.30 & 6.891 & 2.506 & 2.103 & 1.847\\
$P_3$ & 7.08 & 10.815 & 4.551 & 3.124 & 2.858\\
\bottomrule
\end{tabular}
\end{table}

The consistent-mass triangular method is also applied to the Mach~3 step of Section~\ref{sec:stepfine}, with $n=40,80,160$ macro-elements per unit height; the finest meshes run to $T=1$, the others to $T=4$. Density differences are measured against the fine $Q_2$, $n=705$ reference on the $1800\times600$ full-fluid grid, and the position of the reflected shock along $y=0.5$ is compared with that of the reference (Table~\ref{tab:tristep}). All $18$ runs reach their final time. The $T=1$ differences decrease at about first order with mesh size, and $P_3$ has the smallest error constant. At $T=4$ the $P_3$ calculations on the $1/80$ mesh, with $146\,113$ nodes, differ by $2.7\%$ from the reference and place the reflected shock within $0.013$ of the reference position. The $P_1$ and $P_2$ shocks lie $0.10$ to $0.21$ upstream on that mesh.%

\begin{table}[tbp]
\centering\small
\setlength{\tabcolsep}{4pt}
\caption{Consistent-mass triangles on the Mach~3 step: relative density $L^1$ differences in percent from the fine $Q_2$, $n=705$ reference, shift of the reflected shock along $y=0.5$ at $T=4$, and the number of rejected steps of the local viscosity redesign over the three runs of each row. The meshes with $n=40,80,160$ have $4\,193$, $16\,449$ and $65\,153$ nodes for $P_1$, $16\,449$, $65\,153$ and $259\,329$ for $P_2$, and $36\,769$, $146\,113$ and $582\,529$ for $P_3$.}
\label{tab:tristep}
\begin{tabular}{llrrrrrrrr}
\toprule
 & & \multicolumn{3}{c}{$\rho$, $L^1$, $T=1$} & \multicolumn{2}{c}{$\rho$, $L^1$, $T=4$} & \multicolumn{2}{c}{Shift, $T=4$} & \\
\cmidrule(lr){3-5}\cmidrule(lr){6-7}\cmidrule(lr){8-9}
Space & Mesh & $1/40$ & $1/80$ & $1/160$ & $1/40$ & $1/80$ & $1/40$ & $1/80$ & Rejected\\
\midrule
$P_1$ & regular & 7.41 & 4.12 & 2.18 & 11.92 & 7.64 & -0.16 & -0.11 & 0\\
$P_1$ & perturbed & 6.78 & 4.06 & 1.96 & 10.89 & 7.59 & -0.16 & -0.10 & 0\\
$P_2$ & regular & 3.15 & 1.91 & 1.16 & 7.44 & 5.58 & -0.21 & -0.21 & 40\\
$P_2$ & perturbed & 4.28 & 1.98 & 1.24 & 11.21 & 5.27 & -0.41 & -0.16 & 82\\
$P_3$ & regular & 2.82 & 1.55 & 0.88 & 4.82 & 2.69 & -0.01 & -0.01 & 10\\
$P_3$ & perturbed & 2.79 & 1.55 & 0.85 & 4.54 & 2.66 & +0.00 & -0.01 & 3\\
\bottomrule
\end{tabular}
\end{table}

The local redesign of the viscosity is never activated for $P_1$. For $P_2$ and $P_3$ it is activated $135$ times in the $12$ runs, always at the re-entrant corner $(0.6,0.2)$, in all but one case at the first Runge--Kutta stage, and always with the narrowest patch ($\ell=1$). In $133$ of these events only quadrature points violate the bounds while all nodes are admissible. A patch covers $39$ to $47$ nodes for $P_2$ and $77$ to $88$ nodes for $P_3$, at most $0.3\%$ of the nodes. Because the corner keeps producing low states, the augmented viscosity often remains active for most of the run. As for the cubic quadrilaterals, the reconstructed pressure can be slightly negative between the checked points near the corner; the smallest sampled value on the comparison grid at $T=1$ and $T=4$ is $-0.073$.

A near-vacuum test checks the mechanism where the default viscosity is most likely to fail. On the periodic square $[0,10]^2$ take $\rho=1$, $p=0.4$, $v=0$, and $u=-s$ for $x<5$, $u=s$ for $x>5$, with both velocity jumps regularised over one macro-element. At $x=5$ two rarefactions produce a near-vacuum middle state, with $\rho_*=0.0219$ for $s=2$ and $3.1\cdot10^{-4}$ for $s=3$; at $x=0$ two shocks collide. For $s=2$ the data at $x=5$ are the 123 problem of Toro~\cite[Chapter~4]{Toro2009}. Until the waves of the two Riemann problems meet, the exact solution is the superposition of the two exact Riemann solutions, computed with the exact Riemann solver of~\cite[Chapter~4]{Toro2009}. With $P_1$--$P_3$ on regular and perturbed meshes, $s=2,3$, and $48$ to $384$ nodes per direction, all $48$ runs reach $T=0.6$. The mechanism is activated $44$ times, only on perturbed meshes: $37$ times in four $P_2$ runs and $4$ times in two $P_1$ runs, all with $s=2$, and $3$ times in the finest $P_3$ run with $s=3$. The density errors against the exact solution converge at about first order, as expected for this solution, and are $2.1$--$3.2\%$ at $384$ nodes per direction.

\FloatBarrier
\FloatBarrier

\subsection{Curved geometries and large calculations}\label{sec:large}
Consider the Mach~3 flow past a cylinder in a channel, computed in two dimensions in~\cite{GNPT2018,MaierKronbichler2021} and in three dimensions in~\cite{MaierKronbichler2021}. The three-dimensional domain is $[0,4]\times[-1,1]\times[-1,1]$ with a cylinder of radius $0.25$ and diameter $D=0.5$ centred on $(x,y)=(0.6,0)$ and spanning the $z$ direction. Inflow is $(\rho,u,v,w,p)=(1.4,3,0,0,1)$, with downstream outflow and slip conditions on the cylinder and channel walls. The two-dimensional counterpart uses the corresponding planar domain. Both are evolved to $T=5$ with nearly equal total numbers of scalar unknowns (Table~\ref{tab:large}), the three-dimensional calculation with CFL input $0.9$ and the two-dimensional one with CFL input $4$ and subcycling of the AV patch (Section~\ref{sec:viscredesign}).

The stagnation values are compared with a reference obtained independently from a normal shock followed by isentropic deceleration. For upstream Mach number $M_\infty$, let
$r_2=\rho_2/\rho_\infty$ and $q_2=p_2/p_\infty$ be the density and
pressure ratios immediately behind the normal shock, and $M_2$ its
downstream Mach number. The normal-shock relations~\cite[Chapter~3]{Anderson2003} give
\begin{equation}
 r_2=\frac{(\gamma+1)M_\infty^2}{(\gamma-1)M_\infty^2+2},\quad
 q_2=1+\frac{2\gamma}{\gamma+1}(M_\infty^2-1),\quad
 M_2^2=\frac{1+(\gamma-1)M_\infty^2/2}{\gamma M_\infty^2-(\gamma-1)/2}.
\end{equation}
Let $\rho_{0,2}$ and $p_{0,2}$ be the stagnation density and pressure
obtained by isentropic deceleration of that downstream state. Then $\rho_{0,2}/\rho_\infty=r_2[1+(\gamma-1)M_2^2/2]^{1/(\gamma-1)}$ and $p_{0,2}/p_\infty=q_2[1+(\gamma-1)M_2^2/2]^{\gamma/(\gamma-1)}$. With $\delta$ the axial distance from the upstream body surface to the
bow shock, Table~\ref{tab:large} reports the normalised standoff $\delta/D$.

\begin{table}[tb]
\centering\small
\caption{Curvilinear $Q_2$ cylinder calculations at $T=5$, in two dimensions on eight threads of an Apple M2 Max, in three dimensions on 18 threads of the M5 Pro, so the times and costs of the two columns are not comparable. Kernel cost is the elapsed evolution time divided by the number of spatial nodes and RK stages; in two dimensions the elapsed time includes the substeps of the AV patch.}\label{tab:large}
\begin{tabular}{lrr}
\toprule
Quantity & Two dimensions & Three dimensions\\
\midrule
Macro-elements & $2\,228\,564$ & $876\,184$\\
Spatial nodes & $8\,921\,996$ & $7\,137\,500$\\
Scalar unknowns & $35\,687\,984$ & $35\,687\,500$\\
Steps & $51\,629$ & $27\,046$\\
Evolution time [h] & 20.95 & 14.06\\
Cost [ns/node/stage] & 54.6 & 87.4\\
$\delta/D$ & 0.3495 & 0.3502\\
$p_{0,2}/p_\infty$ & 12.057 & 12.020\\
$\rho_{0,2}/\rho_\infty$ & 4.304 & 4.272\\
Rejected step attempts & 72 & 0\\
\bottomrule
\end{tabular}
\end{table}

The normal-shock stagnation reference at Mach~3 is $p_{0,2}/p_\infty=12.061$ and $\rho_{0,2}/\rho_\infty=4.3075$. In three dimensions the computed stagnation pressure differs from it by $-0.34\%$ and the stagnation density by $-0.83\%$. The three-dimensional calculation never needs augmented viscosity: it is a run of the default method. Its smallest stage values are $9.5\cdot10^{-4}\rho_\infty$ and $1.4\cdot10^{-4}p_\infty$. The final state has $\max_i|w_i|=1.47$ and nodal root-mean-square axial velocity $\operatorname{RMS}(w)=(N_h^{-1}\sum_i w_i^2)^{1/2}=0.123$, which grows from $0.016$ at $t=1$; the wake motion is non-planar.

\begin{figure}[tbp]
\centering\includegraphics[width=0.92\linewidth]{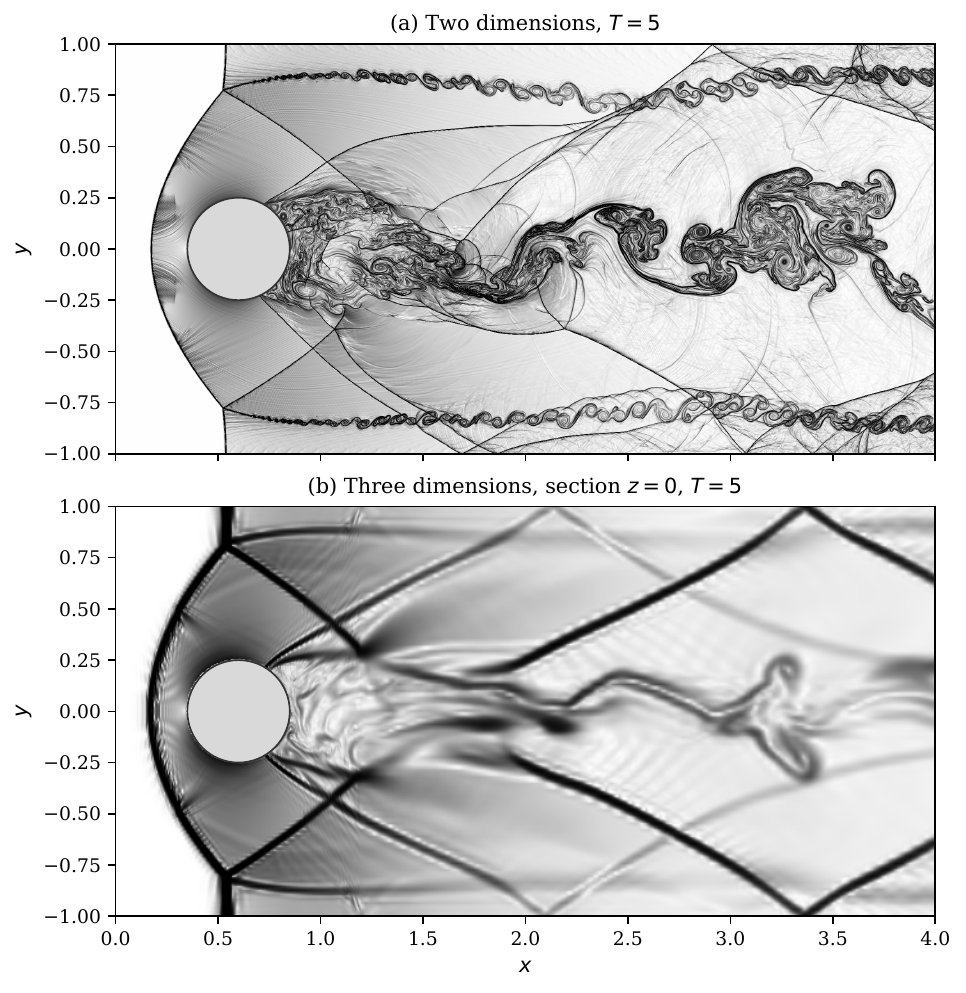}
\caption{Mach~3 cylinder at $T=5$, numerical Schlieren $\exp(-10|\nabla\rho|/g_{\mathrm{ref}})$ with $g_{\mathrm{ref}}$ the $99.6$th percentile of $|\nabla\rho|$. (a) Two-dimensional calculation with $35.7$ million unknowns, CFL input $4$ with subcycling, sampled on a $2000\times1000$ grid. (b) Three-dimensional calculation with $35.7$ million unknowns, CFL input $0.9$, section $z=0$ sampled on a $640\times320$ grid.}\label{fig:cylinder}
\end{figure}

In two dimensions the stagnation pressure and density differ from the reference by $-0.04\%$ and $-0.07\%$. The stand-off distances of the two calculations agree at every output time: at $t=1,\dots,5$ they differ by at most $0.001$ in $\delta/D$, and both grow from $0.312$ at $t=1$ to $0.349$ and $0.350$ at $t=4$, after which the bow shock is stationary. At $T=5$ they are $0.3495$ and $0.3502$, $0.2\%$ apart. The shock layer is thus the same in both calculations, while the wakes differ (Figure~\ref{fig:cylinder}): the two-dimensional wake is a planar street of compact vortices with thin shear layers, the three-dimensional one is more diffuse in the section $z=0$, as expected from its coarser resolution in each direction and its non-planar wake motion. The two-dimensional calculation has $69$ events with $72$ rejected step attempts, $64$ of the events before $t=0.2$ and the other five between $t=0.20$ and $t=3.77$ on the rear of the cylinder; the viscosity is augmented until $t\approx2.77$ and again for $3.77\leq t\leq3.84$ (Section~\ref{sec:viscredesign}). Its smallest nodal values over the run, $5.6\cdot10^{-5}\rho_\infty$ and $1.3\cdot10^{-7}p_\infty$, are reached at $t\approx0.1$ in the start-up transient behind the cylinder, where the first events occur.

%% file: sections/step_fine.tex
\subsection{The sharp step and a fine reference}
\label{sec:stepfine}
The Mach~3 forward-facing step of Woodward and Colella~\cite{WoodwardColella1984} occupies $[0.6,3]\times[0,0.2]$ inside
$[0,3]\times[0,1]$. The incoming and initial state is
$(\rho,u,v,p)=(1.4,3,0,1)$, with slip walls and outflow at $x=3$.
We use the entropy-variable CIP formulation, SSPRK(3,3), the viscosity
parameters of Table~\ref{tab:methodparameters} and the linear cutoff~\eqref{eq:cipcut}. Here $n$ denotes the number
of macro-elements per unit height. The CFL input is $0.9$ for $Q_1$ and
$Q_2$, and $0.75$ for $Q_3$.

\paragraph{Fine calculation and reference fields}
A $Q_2$ calculation with $n=705$ uses $1\,252\,503$ elements,
$5\,015\,653$ spatial nodes and $20\,062\,612$ scalar Euler unknowns.
It reaches $T=4$ in $197\,270$ accepted steps and $16.7$~h on an Apple
M5 Pro with 18 solver threads. Peak resident memory is $6.07$~GiB.
The minimum density and pressure recorded across the Runge--Kutta stages
are $0.02213$ and $0.02606$, respectively. The calculation records zero rejected steps,
so the viscosity is never augmented.
Full double-precision conservative fields, mesh connectivity and GLL
quadrature data are retained at $T=0,0.25,0.5,1,2,3,4$.
The fields at $T=1$ and $T=4$ supply the numerical references for the step
comparisons in this paper.

\begin{figure}[tbp]
\centering\includegraphics[width=\linewidth]{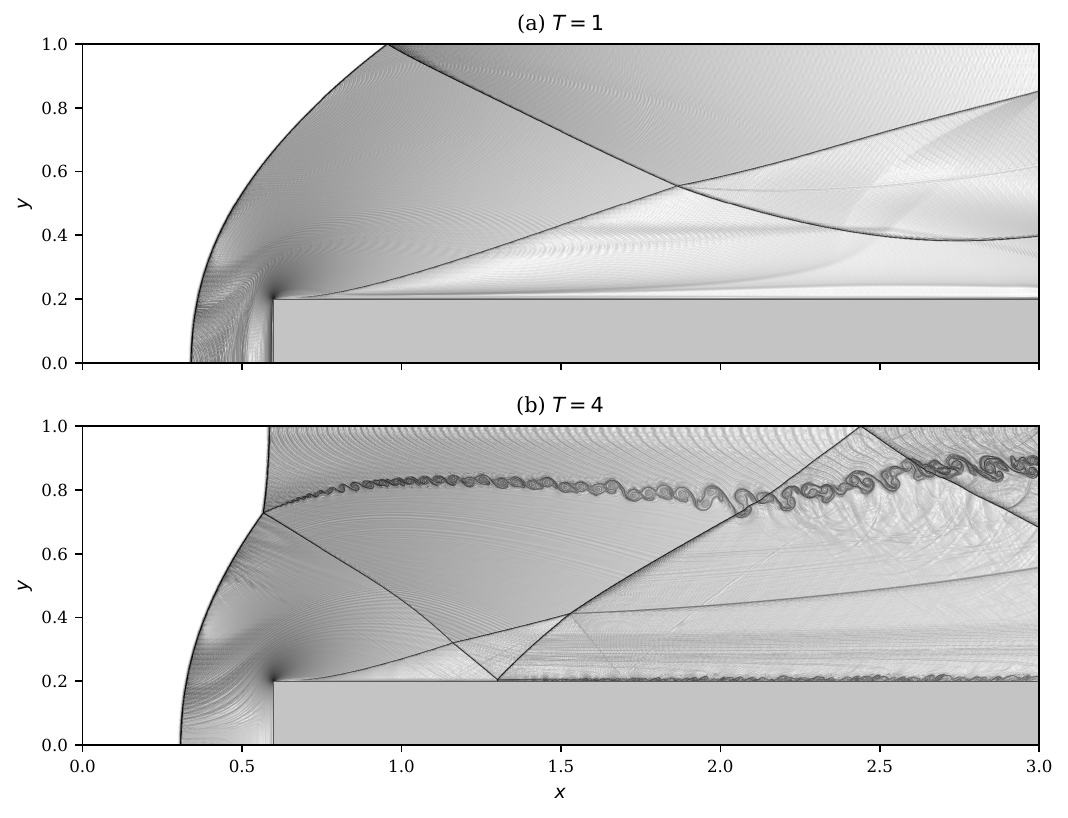}
\caption{Fine Mach~3 sharp-step calculation with $Q_2$, $n=705$ and
$20\,062\,612$ Euler unknowns. Numerical Schlieren at $T=1$ and $T=4$
uses the finite-element density gradient and the common greyscale
$1-\min\{1,\log(1+|\nabla\rho|/0.5)/\log(1+1.4n/0.5)\}$.
Darker regions have larger density gradients.}
\label{fig:step-fine-schlieren}
\end{figure}

Figure~\ref{fig:step-fine-schlieren} shows the fine solution at these two
times. The expanding flow around the corner, the reflected shocks and the
rolling shear layer are resolved together. %

\paragraph{Refinement and cost}
Table~\ref{tab:step-fine-suite} reports the step suite. All runs use eight threads of the
M5 Pro, reach $T=4$, and record zero rejected steps. For each field, the finite-element
polynomial is evaluated at the midpoints of a $1800\times600$ grid over the complete fluid
domain. Relative $L^1$ and $L^2$ differences from the fine reference at the same time use the
corresponding sampled norms of the reference as denominators. The reported time is that of
the time loop to $T=4$; the fields at $T=1$ are saved during the same runs.

\begin{figure}[tbp]
\centering\includegraphics[width=\linewidth]{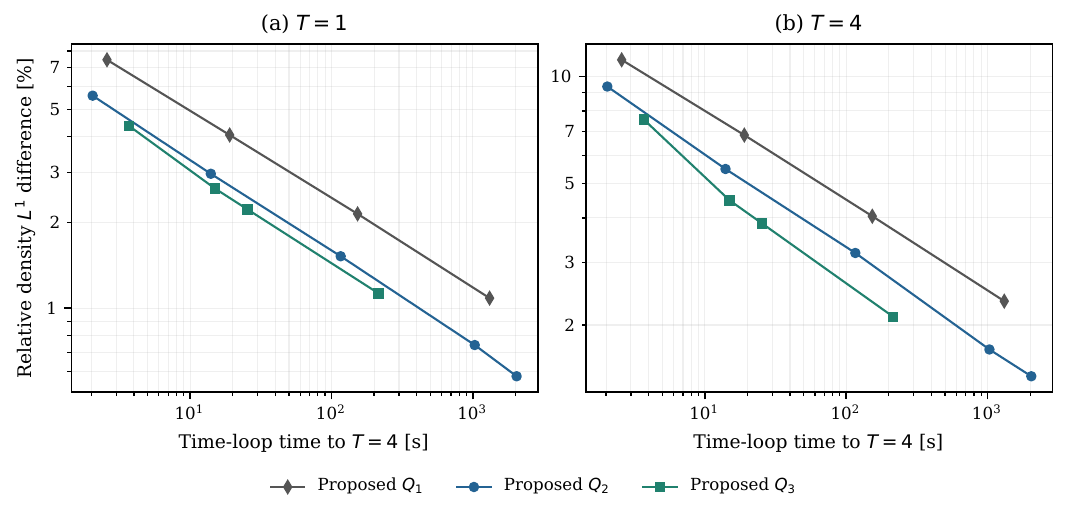}
\caption{Mach~3 step: full-domain density differences from the fine $Q_2$, $n=705$ reference
against the time-loop time to $T=4$ on the M5 Pro with eight threads, at $T=1$ and $T=4$.}
\label{fig:step-fine-errors}
\end{figure}

At $T=1$ and approximately one million unknowns, the density differences from the fine
reference are $1.09\%$ for $Q_1$ and $0.74\%$ for $Q_2$. The full-domain density differences
decay approximately linearly with mesh size, and higher polynomial degree reduces the error
constant: at about $3\times10^5$ unknowns, $Q_1$, $Q_2$ and $Q_3$ give $2.14\%$, $1.52\%$ and
$1.13\%$, and at $T=4$ the same three calculations give $4.05\%$, $3.19\%$ and $2.11\%$
(Figure~\ref{fig:step-fine-errors}). The finest $Q_2$ calculation, $n=200$, differs from the
fine reference by $0.58\%$ at $T=1$ and $1.44\%$ at $T=4$. At a given cost, $Q_3$ is the most
accurate of the three degrees at both times.

\begin{table}[tbp]
\centering\small
\setlength{\tabcolsep}{4pt}
\caption{Mach~3 step on the M5 Pro with eight threads. Relative density $L^1$ and pressure
$L^2$ differences in percent against the fine $Q_2$, $n=705$ reference at the same time, on the
$1800\times600$ full-fluid grid. Steps and time refer to the run to $T=4$. Each configuration
is run once.}
\label{tab:step-fine-suite}
\begin{tabular}{lrrrrrrrr}
\toprule
 & & & & & \multicolumn{2}{c}{$T=1$} & \multicolumn{2}{c}{$T=4$}\\
\cmidrule(lr){6-7}\cmidrule(lr){8-9}
Space & $n$ & Unknowns & Steps & Time [s] & $\rho$, $L^1$ & $p$, $L^2$ & $\rho$, $L^1$ & $p$, $L^2$\\
\midrule
$Q_1$ & 40 & $16\,772$ & 4150 & 2.6 & 7.45 & 19.19 & 11.13 & 27.74\\
$Q_1$ & 80 & $65\,796$ & 8413 & 19.0 & 4.06 & 13.65 & 6.84 & 21.20\\
$Q_1$ & 160 & $260\,612$ & 17136 & 152.8 & 2.14 & 9.76 & 4.05 & 15.98\\
$Q_1$ & 320 & $1\,037\,316$ & 35658 & 1311.9 & 1.09 & 6.62 & 2.33 & 11.50\\
\addlinespace
$Q_2$ & 20 & $16\,772$ & 4675 & 2.0 & 5.58 & 16.61 & 9.37 & 24.98\\
$Q_2$ & 40 & $65\,796$ & 9537 & 14.0 & 2.97 & 11.72 & 5.49 & 18.75\\
$Q_2$ & 80 & $260\,612$ & 19408 & 116.0 & 1.52 & 8.19 & 3.19 & 13.74\\
$Q_2$ & 160 & $1\,037\,316$ & 40034 & 1029.7 & 0.74 & 5.24 & 1.71 & 9.14\\
$Q_2$ & 200 & $1\,619\,204$ & 51006 & 2037.3 & 0.58 & 4.39 & 1.44 & 7.83\\
\addlinespace
$Q_3$ & 15 & $21\,136$ & 7533 & 3.7 & 4.36 & 14.45 & 7.56 & 22.76\\
$Q_3$ & 25 & $57\,904$ & 12745 & 14.9 & 2.63 & 10.89 & 4.48 & 16.67\\
$Q_3$ & 30 & $83\,092$ & 15347 & 25.4 & 2.23 & 9.85 & 3.86 & 15.42\\
$Q_3$ & 60 & $329\,476$ & 31342 & 215.1 & 1.13 & 6.43 & 2.11 & 10.39\\
\bottomrule
\end{tabular}
\end{table}

\paragraph{Positivity}
All proposed step calculations keep density and pressure positive at every node
and quadrature point; for the collocated quadrilaterals the quadrature points are
the GLL nodes. In the refinement suite the smallest stage values are $0.0443$ for density and
$0.0519$ for pressure ($Q_2$, $n=200$). Between the nodes, the reconstructed $Q_3$ pressure can be negative on the step wall just downstream
of the corner (down to $-0.32$ on a fine sampling window), which, as for the triangles of
Section~\ref{sec:trinum}, concerns the reconstruction between the points at which the method is
defined and checked.

\begin{figure}[tbp]
\centering\includegraphics[width=\linewidth]{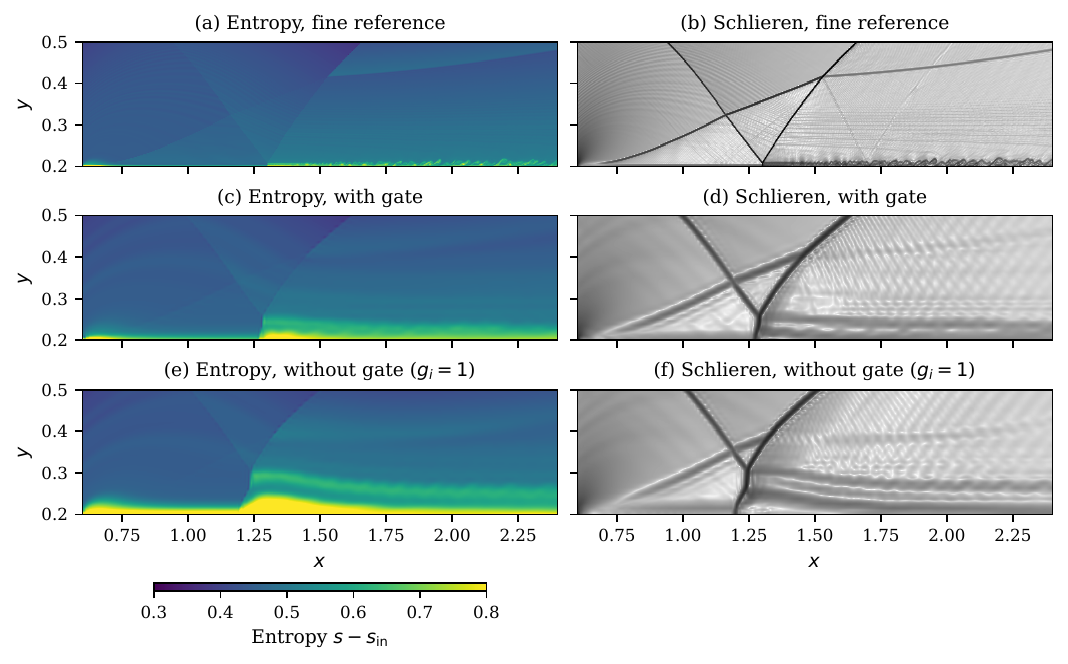}
\caption{Mach~3 step at $T=4$ near the step surface: entropy $s-s_{\rm in}$ (left) and numerical
Schlieren of the density (right) for the fine $Q_2$, $n=705$ reference (a, b), the method with $Q_2$,
$n=80$ (c, d), and the same calculation without the compression gate, $g_i=1$ (e, f). The fields are
sampled at the cell midpoints of a $1200\times400$ grid; the greyscale is that of
Figure~\ref{fig:step-fine-schlieren} with $n=400$.}
\label{fig:stepgate}
\end{figure}

\paragraph{Compression gate}
The expansion at the corner produces density and pressure troughs along the wall. Without the gate
in~\eqref{eq:sensor}, that is with $g_i=1$, the sensor treats them as crests and adds viscosity there.
Figure~\ref{fig:stepgate} compares the two $Q_2$, $n=80$ calculations at $T=4$. Without the gate, the
entropy produced at the corner forms a thicker wall layer: just above the step surface, for
$0.65<x<1.15$, the mean of $s-s_{\rm in}$, with $s_{\rm in}$ the inflow value, is $0.84$, against
$0.71$ with the gate and $0.49$ in the fine reference. The layer changes the reflection of the shock
coming from the upper wall at the step surface. Its foot moves upstream to $x=1.20$, from $1.27$ with
the gate and $1.30$ in the reference, and the Mach stem rises about $0.11$ above the surface, against
$0.06$ with the gate; the reference shows no stem at the resolution of the figure. Removing the gate increases
the density difference from the reference by $44\%$ at $T=1$, from $1.52\%$ to $2.20\%$, and by
$72\%$ at $T=4$, from $3.19\%$ to $5.48\%$, at the same cost.

%% file: sections/benchmark.tex
\section{Comparison with other methods}\label{sec:ryujin}
This section compares the method with the continuous and discontinuous finite element options of
\texttt{ryujin}, a production code with invariant-domain preservation by convex limiting. On the remote-discontinuity test the proposed method uses CFL input $0.8$,
as in Section~\ref{sec:localtest}; no stage fails there, so these are runs of the default method. On the
step and the cylinder the proposed method runs at its most efficient setting, CFL input $4$ with
subcycling of the AV patch (Section~\ref{sec:viscredesign}). The \texttt{ryujin} runs use the CFL inputs
set by its authors in the distributed package: for \texttt{ryujin} cG the upper bound $0.9$ of its default CFL range, which its
Mach~3 cylinder examples also use, with the time integrator \texttt{erk 33}. For \texttt{ryujin} dG we run only the remote-discontinuity test, which contains a shock, with the value $0.9$ and the scheme
\texttt{erk 33} of its dG Mach~3 cylinder example. This is more favourable for \texttt{ryujin} than the value $0.5$
with \texttt{erk 54} of its isentropic-vortex example, which gives errors larger by up to a factor of $8$ at twice
the time. These values are not tuned to the individual tests; our CFL input $4$ was chosen on the cylinder (Section~\ref{sec:viscredesign}) and is used unchanged on the step.
\subsection{Comparison protocol}
The continuous finite element implementation of \texttt{ryujin} is described by Maier and Kronbichler~\cite{MaierKronbichler2021}. The build identifies itself as version 2.5.0 and uses deal.II 9.7.0~\cite{Arndt2021dealII} and p4est 2.8.7~\cite{Burstedde2011p4est}. We compiled it from source with the default release flags of deal.II (\texttt{-O2}); the proposed solver is compiled with \texttt{-O3 -mcpu=native}. Rebuilding \texttt{ryujin} with \texttt{-O3} and Apple-specific tuning changed its times by less than $1\%$ on five of the cases below. All comparisons run both codes on eight threads of an otherwise idle Apple M5 Pro with 64~GiB of memory, one calculation at a time. We write \texttt{ryujin} cG for its continuous Galerkin implementation; the code label \texttt{erk 33} denotes its explicit three-stage third-order Runge--Kutta scheme. The \texttt{ryujin} cG $Q_1$ and cG $Q_2$ runs use entropy-viscosity factors $1$ and $0.5$ and the default limiter. Each input uses the corresponding implementation's time-step definition. The \texttt{ryujin} fields are mapped onto the node layout of the proposed method and evaluated with the same error routines. On the remote-discontinuity test we also run the discontinuous Galerkin implementation of \texttt{ryujin}~\cite{KronbichlerMaierTomas2025}, denoted dG, with $Q_2$ and $Q_3$ elements and entropy-viscosity factors $0.5$ and $0.25$. For dG, $N$ counts the nodal degrees of freedom per direction, $k+1$ per cell, and the errors are evaluated from double-precision dumps of the cell polynomials with the same quadrature.

The reported time is that of the time-integration loop; for \texttt{ryujin} we subtract from its
time-loop timer the error-evaluation, interpolation and output phases that this timer includes.

\subsection{Dispersion generated by a remote discontinuity}
The remote-discontinuity test of Section~\ref{sec:localtest} isolates the dispersion-control mechanism. The density error is measured at $T=2$ on $[5,6.5]\times[0,10]$, where the smooth vortex remains separated from the discontinuity. The \texttt{ryujin} cG $Q_1$, cG $Q_2$ and dG $Q_2$ runs use $N=60,120,240,480$ nodes per direction, dG $Q_3$ uses $N=80,160,240,480$. For the comparison in Table~\ref{tab:ryujin-dispersion}, all methods have $240^2$ spatial degrees of freedom per conserved component, or $230\,400$ Euler unknowns.

\begin{table}[tbp]
\centering\small
\caption{Remote-discontinuity test at $T=2$ and $230\,400$ Euler unknowns, on the M5 Pro with eight threads. Local density errors are measured against the unperturbed smooth vortex on the observation strip.}\label{tab:ryujin-dispersion}
\begin{tabular}{lrrr}
\toprule
Scheme & Steps & Time [s] & Local density $L^2$ error\\
\midrule
Proposed $Q_1$ & $715$ & $5.73$ & $7.90\times10^{-6}$\\
Proposed $Q_2$ & $805$ & $4.38$ & $9.78\times10^{-7}$\\
Proposed $Q_3$ & $953$ & $4.64$ & $5.94\times10^{-8}$\\
Proposed $Q_4$ & $1117$ & $5.48$ & $5.10\times10^{-9}$\\
\texttt{ryujin} cG $Q_1$ & $98$ & $1.47$ & $5.45\times10^{-5}$\\
\texttt{ryujin} cG $Q_2$ & $333$ & $8.41$ & $1.13\times10^{-4}$\\
\texttt{ryujin} dG $Q_2$ & $372$ & $7.81$ & $1.05\times10^{-5}$\\
\texttt{ryujin} dG $Q_3$ & $739$ & $23.28$ & $1.51\times10^{-7}$\\
\bottomrule
\end{tabular}
\end{table}

\begin{figure}[tbp]
\centering\includegraphics[width=\linewidth]{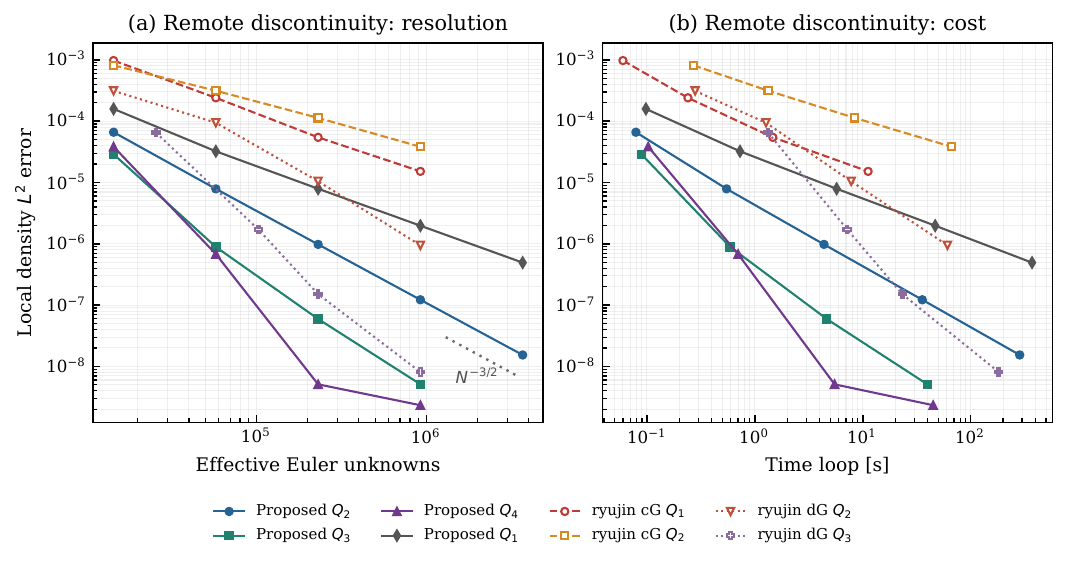}
\caption{Remote-discontinuity test on the M5 Pro: local density error versus Euler unknowns and time-loop cost. Lines connect recorded measurements. The grey dotted guide in panel (a) shows the $N^{-3/2}$ scaling, corresponding to $h^3$ at fixed degree in two dimensions, where, in the guide label only, $N$ denotes the Euler unknown count rather than the nodes per direction.}\label{fig:benchmark-dispersion}
\end{figure}

Every proposed degree has a smaller error than the \texttt{ryujin} cG configurations at equal unknowns, and than dG $Q_2$ except for $Q_1$ on the finest mesh, $1.97\times10^{-6}$ against $9.44\times10^{-7}$ at $480^2$ nodes (Figure~\ref{fig:benchmark-dispersion}). The \texttt{ryujin} cG $Q_1$ error is $5.45\times10^{-5}$ in $1.47$~s; the proposed $Q_2$ method reaches $7.87\times10^{-6}$ on the mesh with $120^2$ nodes in $0.55$~s. The \texttt{ryujin} dG $Q_3$ configuration lies between the proposed $Q_2$ and $Q_3$ methods in accuracy, $1.51\times10^{-7}$ against $9.78\times10^{-7}$ and $5.94\times10^{-8}$, and takes $5.3$ and $5.0$ times their time.

\subsection{Sharp step}
\begin{figure}[tbp]
\centering\includegraphics[width=\linewidth]{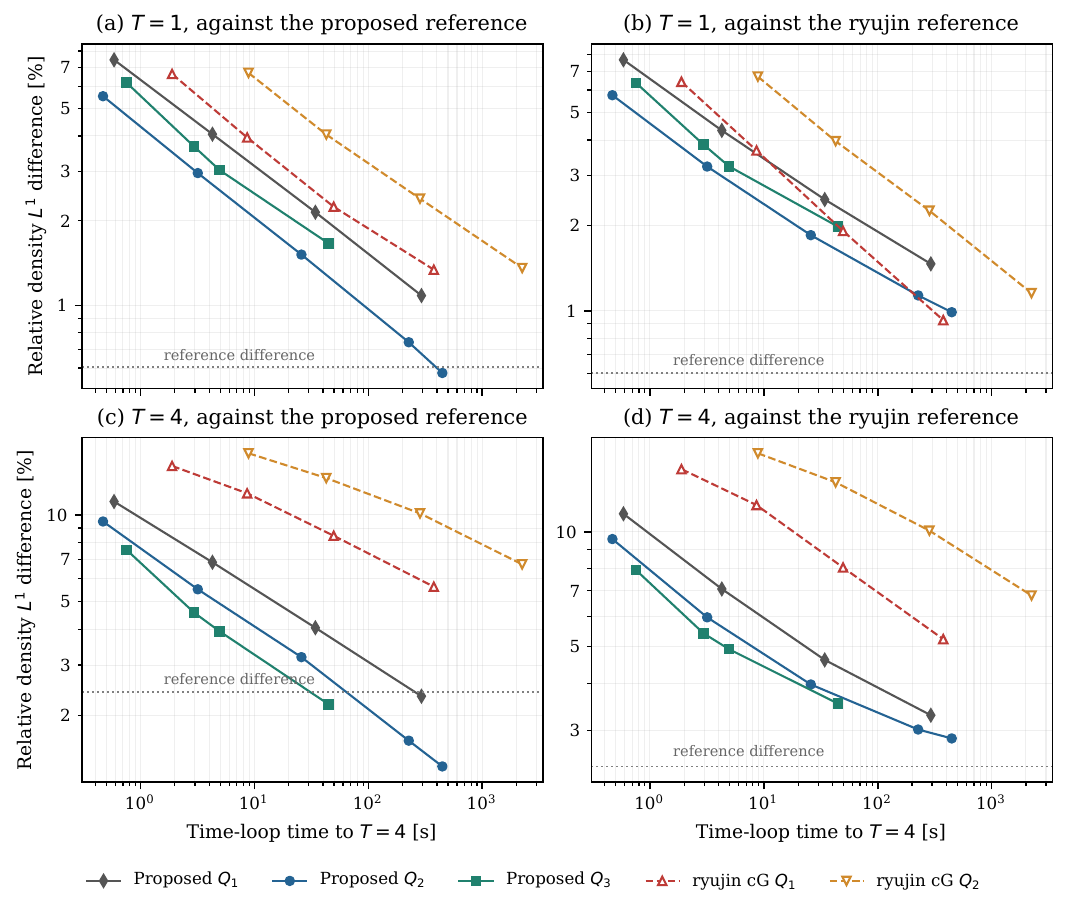}
\caption{Mach~3 step: full-domain density differences against the time-loop
time to $T=4$ on the M5 Pro with eight threads, for the proposed method (filled
markers) and \texttt{ryujin} (open markers). Top: $T=1$; bottom: $T=4$. Left:
against the fine $Q_2$, $n=705$ reference; right: against the \texttt{ryujin}
cG $Q_1$, $n=1280$ reference. The dotted line is the difference between the two
references.}
\label{fig:benchmark-step}
\end{figure}

For the step, the sharp-corner mesh is identical to the geometry of
Section~\ref{sec:stepfine}. Table~\ref{tab:step-ryujin} and Figure~\ref{fig:benchmark-step}
give the results against two references, the proposed fine $Q_2$, $n=705$
field and a \texttt{ryujin} cG $Q_1$ field with $16.5$ million unknowns.
The \texttt{ryujin} fields are mapped onto the proposed node layout and
evaluated with the same routine. They are written in single precision, which
is adequate for differences of order $10^{-3}$ and larger.

At $T=1$ the comparison depends on the reference. Against the proposed
reference, the proposed $Q_2$ calculation with $260\,612$ unknowns gives
$1.52\%$, with $26$~s for the run to $T=4$, and \texttt{ryujin} cG $Q_1$ with
$1\,037\,316$ unknowns gives $1.34\%$, with $376$~s for its run. Against the \texttt{ryujin} reference the same two
calculations give $1.85\%$ and $0.93\%$; there the proposed $Q_2$ calculation
with $1\,619\,204$ unknowns, $0.99\%$ in $446$~s for the run to $T=4$, nearly matches
\texttt{ryujin} cG $Q_1$. At $T=4$ the proposed method is more accurate at every resolution and
against both references: the same pair gives $3.20\%$ and $5.62\%$ against the
proposed reference, and $3.97\%$ and $5.22\%$ against the \texttt{ryujin}
reference, at less than one fourteenth of the time. On the finest meshes the proposed errors at
$T=4$ are $1.33$ to $2.34\%$ against the proposed reference and $2.86$ to $3.53\%$ against the
\texttt{ryujin} reference, comparable to the $2.42\%$ difference between the two references.

$Q_1$ and $Q_2$ have no event at this setting, so their errors are those of
CFL input $0.9$ to within $0.15$ percentage point, at $4.4$ times fewer steps.
$Q_3$ has the corner event of Section~\ref{sec:viscredesign} on every mesh. The
first-order patch at the corner raises its $T=1$ error against the proposed reference by $35$ to $47\%$
relative to its assessment CFL input $0.75$ (for example from $1.13\%$ to $1.66\%$ at $n=60$),
and by at most $4\%$ at $T=4$. At $T=1$ the $Q_3$ calculations are therefore no
better than $Q_2$ at equal cost.

\begin{table}[tbp]
\centering\small
\setlength{\tabcolsep}{4pt}
\caption{Mach~3 step, proposed method (CFL input $4$, subcycling) and \texttt{ryujin}, on the M5 Pro with eight threads. Relative density $L^1$
differences in percent against the fine $Q_2$, $n=705$ reference (``prop.'')
and the \texttt{ryujin} cG $Q_1$, $n=1280$ reference (``ryu.''), on the
$1800\times600$ full-fluid grid. Steps and time refer to the run to $T=4$.
Each configuration is run once.}
\label{tab:step-ryujin}
\begin{tabular}{lrrrrrrrr}
\toprule
 & & & & & \multicolumn{2}{c}{$T=1$} & \multicolumn{2}{c}{$T=4$}\\
\cmidrule(lr){6-7}\cmidrule(lr){8-9}
Scheme & $n$ & Unknowns & Steps & Time [s] & prop. & ryu. & prop. & ryu.\\
\midrule
Proposed $Q_1$ & 40 & $16\,772$ & 934 & 0.6 & 7.45 & 7.67 & 11.13 & 11.16\\
Proposed $Q_1$ & 80 & $65\,796$ & 1894 & 4.3 & 4.06 & 4.32 & 6.84 & 7.08\\
Proposed $Q_1$ & 160 & $260\,612$ & 3856 & 34.2 & 2.14 & 2.47 & 4.05 & 4.60\\
Proposed $Q_1$ & 320 & $1\,037\,316$ & 8024 & 292.4 & 1.09 & 1.46 & 2.34 & 3.29\\
\addlinespace
Proposed $Q_2$ & 20 & $16\,772$ & 1053 & 0.5 & 5.53 & 5.76 & 9.49 & 9.57\\
Proposed $Q_2$ & 40 & $65\,796$ & 2146 & 3.2 & 2.95 & 3.23 & 5.51 & 5.96\\
Proposed $Q_2$ & 80 & $260\,612$ & 4368 & 25.8 & 1.52 & 1.85 & 3.20 & 3.97\\
Proposed $Q_2$ & 160 & $1\,037\,316$ & 9013 & 226.3 & 0.74 & 1.13 & 1.64 & 3.02\\
Proposed $Q_2$ & 200 & $1\,619\,204$ & 11477 & 446.1 & 0.58 & 0.99 & 1.33 & 2.86\\
\addlinespace
Proposed $Q_3$ & 15 & $21\,136$ & 1407 & 0.8 & 6.19 & 6.37 & 7.56 & 7.94\\
Proposed $Q_3$ & 25 & $57\,904$ & 2381 & 3.0 & 3.67 & 3.86 & 4.57 & 5.41\\
Proposed $Q_3$ & 30 & $83\,092$ & 2867 & 4.9 & 3.02 & 3.23 & 3.93 & 4.91\\
Proposed $Q_3$ & 60 & $329\,476$ & 5860 & 44.7 & 1.66 & 1.98 & 2.19 & 3.53\\
\addlinespace
\texttt{ryujin} cG $Q_1$ & 40 & $16\,772$ & 741 & 1.9 & 6.64 & 6.42 & 14.81 & 14.62\\
\texttt{ryujin} cG $Q_1$ & 80 & $65\,796$ & 1483 & 8.6 & 3.95 & 3.68 & 11.89 & 11.76\\
\texttt{ryujin} cG $Q_1$ & 160 & $260\,612$ & 2977 & 49.6 & 2.24 & 1.91 & 8.46 & 8.06\\
\texttt{ryujin} cG $Q_1$ & 320 & $1\,037\,316$ & 5973 & 375.6 & 1.34 & 0.93 & 5.62 & 5.22\\
\addlinespace
\texttt{ryujin} cG $Q_2$ & 20 & $16\,772$ & 2440 & 8.9 & 6.70 & 6.70 & 16.40 & 16.10\\
\texttt{ryujin} cG $Q_2$ & 40 & $65\,796$ & 4899 & 42.7 & 4.05 & 3.96 & 13.44 & 13.51\\
\texttt{ryujin} cG $Q_2$ & 80 & $260\,612$ & 9847 & 284.1 & 2.40 & 2.25 & 10.12 & 10.08\\
\texttt{ryujin} cG $Q_2$ & 160 & $1\,037\,316$ & 19845 & 2239.3 & 1.36 & 1.15 & 6.73 & 6.80\\
\midrule
\multicolumn{5}{l}{Difference between the two references} & \multicolumn{2}{c}{0.60} & \multicolumn{2}{c}{2.42}\\
\bottomrule
\end{tabular}
\end{table}

\subsection{Mach 3 flow past a cylinder}
The two-dimensional cylinder of Section~\ref{sec:large} is computed to $T=4$ at three resolutions with the proposed curved $Q_1$ and $Q_2$ solvers and \texttt{ryujin} cG $Q_2$, and at four with \texttt{ryujin} cG $Q_1$. The proposed $Q_1$ and $Q_2$ calculations use the same nodes. Density and pressure are compared at $T=1$ with the proposed calculation with $35.7$ million unknowns of Section~\ref{sec:large} on a common $1000\times500$ sampling grid, excluding a narrow neighbourhood of the obstacle and the outer boundaries. As a measure of the uncertainty of this reference we also give its difference from a proposed calculation with $9.5$ million unknowns at CFL input $0.9$, which has no event. The proposed method runs at CFL input $4$ with subcycling.

\begin{figure}[tbp]
\centering\includegraphics[width=0.92\linewidth]{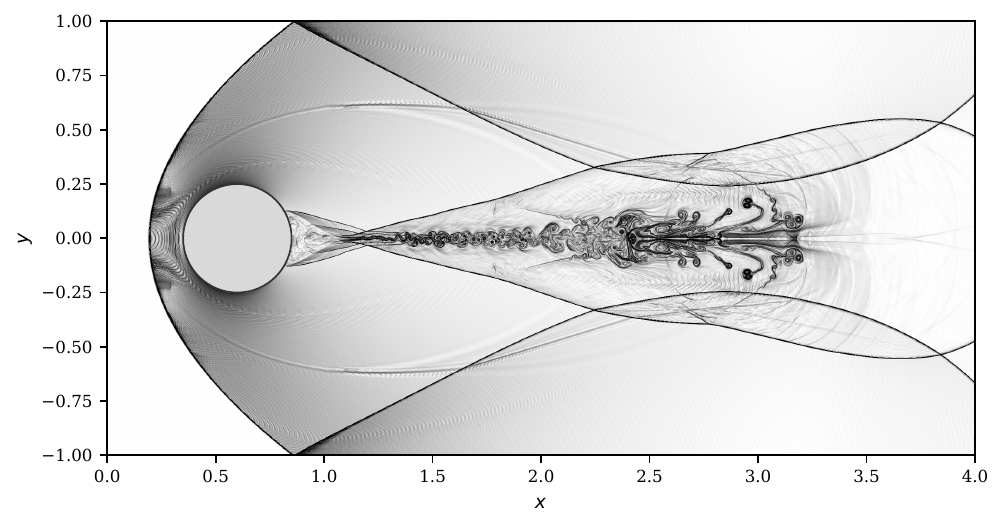}
\caption{Mach~3 cylinder at $T=1$, numerical Schlieren $\exp(-10|\nabla\rho|/g_{\mathrm{ref}})$ with $g_{\mathrm{ref}}$ the $99.6$th percentile of $|\nabla\rho|$, of the proposed calculation with $35.7$ million unknowns that serves as the reference of Table~\ref{tab:ryujin-shocks}, sampled on a $2000\times1000$ grid.}\label{fig:cylinder-T1}
\end{figure}

Figure~\ref{fig:cylinder-T1} shows the reference calculation at $T=1$. The bow shock and the shock layer are established, and the wake is at the onset of turbulence: the shear layers behind the cylinder roll up into vortices, while the density still differs from its mirror image about the axis by only $0.16\%$ in the relative $L^1$ norm. We do not compare the fields at later times. By $T=4$ the wake is fully turbulent, as at $T=5$ in Figure~\ref{fig:cylinder}, and trajectories that differ by rounding separate. A repeat of the proposed $Q_1$ calculation with $2.4\times10^6$ unknowns that differs only in the times at which it stops for output has the same density difference at $T=1$, $1.36\%$, but $7.13\%$ instead of $8.56\%$ at $T=4$. The closure point of the wake of the reference calculation moves by more than one diameter between $t=3$, $4$ and $5$. A pointwise difference in the wake at these times therefore does not measure accuracy. Time averages would require averaging windows over which the flow is statistically stationary, which these calculations do not establish.

\begin{table}[tbp]
\centering\small
\caption{Two-dimensional Mach~3 cylinder on the M5 Pro with eight threads, proposed method at CFL input $4$ with subcycling. Relative differences in percent at $T=1$ from the proposed $35.7$-million-unknown calculation of Section~\ref{sec:large} on the common sampling grid; the last row is the difference of a proposed $9.5$-million-unknown calculation at CFL input $0.9$ from it. Steps and time refer to the run to $T=4$.}\label{tab:ryujin-shocks}
\begin{tabular}{lrrrrr}
\toprule
Scheme & Unknowns & Steps & Time [s] & $\rho$, $L^1$ & $p$, $L^2$\\
\midrule
Proposed $Q_1$ & $150\,000$ & $2444$ & 6.4 & 3.48 & 10.92\\
 & $600\,000$ & $4413$ & 41.4 & 2.22 & 7.52\\
 & $2\,400\,000$ & $9123$ & 352.4 & 1.36 & 4.78\\
\addlinespace
Proposed $Q_2$ & $150\,000$ & $2723$ & 12.2 & 2.73 & 9.84\\
 & $600\,000$ & $4888$ & 90.5 & 1.94 & 6.75\\
 & $2\,400\,000$ & $10\,379$ & 929.5 & 1.07 & 3.98\\
\addlinespace
\texttt{ryujin} cG $Q_1$ & $37\,888$ & $1199$ & 5.0 & 5.92 & 14.79\\
 & $149\,504$ & $2350$ & 24.8 & 3.31 & 10.05\\
 & $593\,920$ & $4665$ & 168.0 & 1.83 & 6.56\\
 & $2\,367\,488$ & $9418$ & 1320.4 & 1.14 & 3.89\\
\addlinespace
\texttt{ryujin} cG $Q_2$ & $37\,888$ & $4145$ & 24.8 & 5.43 & 15.52\\
 & $149\,504$ & $8085$ & 138.9 & 3.27 & 10.78\\
 & $593\,920$ & $16\,024$ & 1052.2 & 1.88 & 7.13\\
\midrule
\multicolumn{4}{l}{$9.5$ million unknowns, CFL input $0.9$} & 0.85 & 2.26\\
\bottomrule
\end{tabular}
\end{table}

\begin{figure}[tbp]
\centering\includegraphics[width=\linewidth]{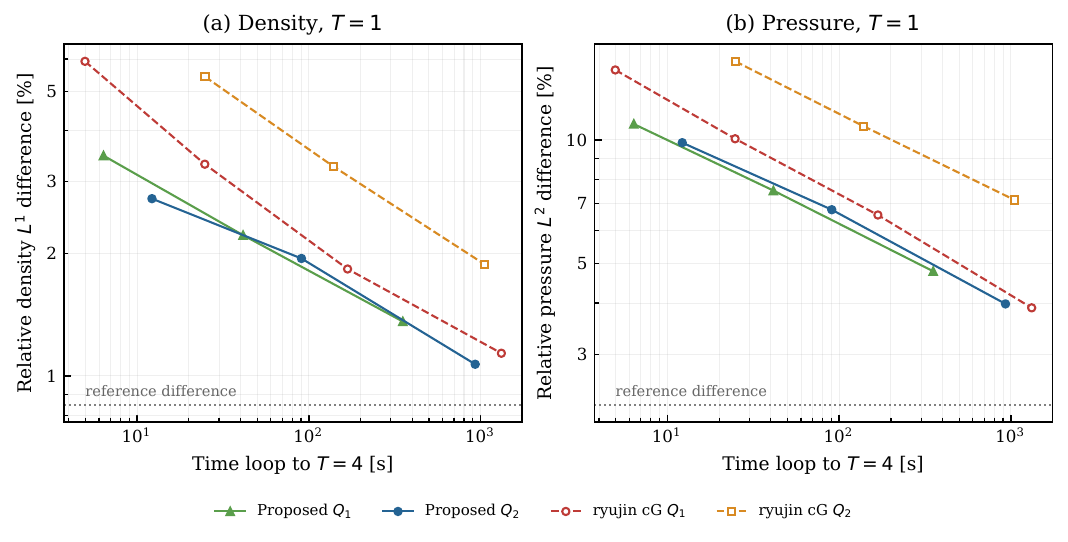}
\caption{Two-dimensional Mach~3 cylinder: relative density $L^1$ (left) and pressure $L^2$ (right) differences at $T=1$ from the $35.7$-million-unknown proposed calculation against the time-loop time to $T=4$ on the M5 Pro with eight threads. Proposed $Q_1$ and $Q_2$ methods at CFL input $4$ with subcycling. The dotted lines are the differences of the $9.5$-million-unknown calculation from the reference.}
\label{fig:benchmark-shock-cost}
\end{figure}

The proposed $Q_2$ method and \texttt{ryujin} cG $Q_1$ have nearly the same density differences at similar numbers of unknowns: $1.94\%$ and $1.83\%$ at about $6\times10^5$ unknowns, and $1.07\%$ and $1.14\%$ at about $2.4\times10^6$ (Table~\ref{tab:ryujin-shocks} and Figure~\ref{fig:benchmark-shock-cost}). The proposed $Q_2$ runs take $0.54$ and $0.70$ times the time of the \texttt{ryujin} cG $Q_1$ runs, with about the same number of steps; on the coarsest pair the proposed method is also more accurate, $2.73\%$ against $3.31\%$, in half the time. Its events (one, four and ten on the three meshes) occur near the wake axis before $t=0.45$, and the subcycled patches have at most $96$, $162$ and $517$ nodes. The proposed $Q_1$ method has no event. At equal unknowns its density differences are larger than those of \texttt{ryujin} cG $Q_1$, $2.22\%$ against $1.83\%$ and $1.36\%$ against $1.14\%$, but its runs take $3.7$ to $4.1$ times less time, and it reaches $1.36\%$ in $352$~s, against $1.83\%$ in $168$~s and $1.14\%$ in $1320$~s for \texttt{ryujin} cG $Q_1$. %
On this test the proposed method at CFL input $4$ with subcycling reaches about the accuracy of \texttt{ryujin} cG $Q_1$, with runs that take $1.4$ to $2.0$ times less time for $Q_2$; for $Q_1$ the runs take about four times less time at equal unknowns, with larger differences.

%% file: sections/conclusion.tex
\section{Conclusions}\label{sec:conclusion}

We have presented a continuous finite element method in which dispersion control and subgrid viscosity act on two representations of the same nodal state. A macro-face CIP term acts on the high-order approximation, while a nonlinear graph viscosity, driven by a compression-gated gradient-jump indicator, acts on a low-order subgrid. The dissipative stencil therefore remains nearest-neighbour as the degree increases, and the viscosity decays rapidly in smooth regions. For admissible states on periodic collocated GLL meshes the entropy-variable penalty gives a global semidiscrete entropy inequality (Proposition~\ref{prop:entropy-cip}). Robustness is obtained without limiting or repair: where a stage fails, the viscosity is increased locally and the step repeated, which keeps the scheme conservative and the augmented term entropy dissipative.

The remote-discontinuity test gives the clearest evidence for the construction. Without CIP, shock-generated errors reach the smooth observation region and the convergence rates fall below one. With CIP, high-order convergence is restored, and at $480^2$ nodes the errors are smaller by factors of $77$ to $2.9\cdot10^{5}$ for $Q_1$ to $Q_4$. The same effect is observed in three dimensions and with consistent-mass triangles. On the step, a calculation with $2\cdot10^{7}$ unknowns supplies a reference, and the errors decrease under refinement with smaller constants at higher degree.

When dispersion pollution in smooth regions is the quantity of interest, the proposed schemes of every degree are more accurate than the \texttt{ryujin} cG configurations at equal unknowns, by up to four orders of magnitude at higher degree, and the higher-degree schemes are faster at a given accuracy; $Q_3$ and $Q_4$ are also more accurate than its dG configurations. On the step at $T=4$ the proposed method is more accurate than \texttt{ryujin} at every resolution and reaches the accuracy of its finest calculation more than ten times faster. On the cylinder, before the wake becomes turbulent, the $Q_2$ method matches \texttt{ryujin} cG $Q_1$ at similar numbers of unknowns with runs that take $1.4$ to $2.0$ times less time, and the $Q_1$ method is about four times faster at slightly larger differences.

%% file: sections/appendix.tex
\section{Maximal wave-speed estimate}\label{app:wavespeed}
This appendix specifies the estimate $\lambda(U_i,U_j,n)$ used in the unswitched graph
coefficients~\eqref{eq:graphscale} and their tensor-product counterparts. Let
$v_L=u_L\cdot n$, $v_R=u_R\cdot n$, $\delta v=v_L-v_R$,
$z=(\gamma-1)/(2\gamma)$ and $b=(\gamma+1)/(2\gamma)$.
Subscripts $L,R$ on $p,c$ refer to the two states. Define the trial intermediate pressure $P_{\rm tr}$
and, for any trial pressure $P\geq0$, the speed functions
\begin{align}
 P_{\rm tr}&=\left[
 \frac{c_L+c_R+\tfrac12(\gamma-1)\delta v}
 {c_Lp_L^{-z}+c_Rp_R^{-z}}\right]_+^{1/z},\nonumber\\
 \psi(P,p)&=\sqrt{1+b[P/p-1]_+},\qquad
 \lambda_0=\max\{|v_L|+c_L,\ |v_R|+c_R\},\nonumber\\
 \Lambda(P)&=\max\{\lambda_0,\,
 |v_L-c_L\psi(P,p_L)|,\ |v_R+c_R\psi(P,p_R)|\}.
 \label{eq:wavespeed}
\end{align}
The Cartesian and curved two-dimensional $Q_k$ kernels set $P=p_{\max}$ unless $\delta v>f_{\max}$,
in which case $P=\max(p_{\max},P_{\rm tr})$, and return $\Lambda(P)$.
Here $p_{\max}=\max(p_L,p_R)$, $p_{\min}=\min(p_L,p_R)$,
$y=p_{\max}/p_{\min}$, and
$f_{\max}=(c_{\min}/\gamma)(y-1)/\sqrt{1+b(y-1)}$, where $c_{\min}$
belongs to the state with pressure $p_{\min}$. The triangular and hexahedral
kernels return $\lambda_0$ for $\delta v\leq0$ and
$\Lambda(P_{\rm tr})$ for $\delta v>0$.

\section{Proof of the entropy inequality}\label{app:entropy}
\begin{proof}[Proof of Proposition~\ref{prop:entropy-cip}]
Take $V_h=v_h$ in \eqref{eq:entropymethod}. Since the interpolation and
mass quadrature use the same nodes and the mesh is fixed,
\begin{equation}
 m_h(\partial_tU_h,v_h)
 =\sum_iM_i\partial_tU_i\cdot\eta'(U_i)
 =\frac{\mathrm d}{\mathrm dt}\mathcal E_h(U_h).
 \label{eq:entropychainrule}
\end{equation}
The two-point entropy-conservative flux satisfies Tadmor's
compatibility identity~\cite{Tadmor1987}, with entropy potential $\Psi_\ell$,
\[
 (v_j-v_i)\cdot F_\ell^{\rm EC}(U_i,U_j)
 =\Psi_\ell(U_j)-\Psi_\ell(U_i),\qquad
 \Psi_\ell(U)=v(U)\cdot F_\ell(U)-q_\ell(U).
\]
The flux-differencing argument~\cite{FisherCarpenter2013}, using summation
by parts together with the discrete metric identities and cancellation
of shared face contributions, therefore gives
$a_h^{\rm EC}(U_h,v_h)=0$ under periodic identification.

The entropy test of \eqref{eq:entropy-cip-variant} is precisely
$D_{\rm CIP}$ in \eqref{eq:entropy-cip-balance}. Its terms are
nonnegative because $\kappa_{Fq}\geq0$ and $B_{Fq}$ is positive
definite. Moreover, $\Pi_{\rm sub}v_h$ has nodal coefficients $v_i$,
so the graph form gives $D_{\rm visc}$. The admissible set $\mathcal A$
is convex. Hence, with $\Delta U_{ij}=U_j-U_i$,
\[
 (U_j-U_i)\cdot(v_j-v_i)
 =\int_0^1\Delta U_{ij}^{\top}
 H(U_i+\theta\Delta U_{ij})\Delta U_{ij}\,\mathrm d\theta\geq0.
\]
Since $d_{ij}\geq0$, the graph contribution is nonnegative. These
identities prove \eqref{eq:entropy-cip-balance}. Integrating in time
gives the inequality. The coefficients $B_{Fq}$, $\kappa_{Fq}$ and $d_{ij}$ are evaluated at the current state in the residual.
\end{proof}

The penalty~\eqref{eq:entropy-cip-variant} vanishes on constant test functions and therefore
retains the componentwise conservation property of the interior
assembly. It also retains the constant-state linearisation of the
conserved-variable penalty~\eqref{eq:cip}. Indeed, for a fixed admissible state $U_*$, a perturbation
$Z_h\in X_h$, and scalar amplitude $\epsilon\to0$, set
$U_h=U_*+\epsilon Z_h$. Then
\begin{equation}
 B_{Fq}\jump{\partial_{n_F}I_hv(U_h)}_{Fq}
 =\epsilon\jump{\partial_{n_F}Z_h}_{Fq}+O(\epsilon^2).
 \label{eq:entropyciplinearisation}
\end{equation}
This follows from $v(U_*+\epsilon Z)=v(U_*)+
\epsilon H(U_*)Z+O(\epsilon^2)$ and
$B_{Fq}=H(U_*)^{-1}+O(\epsilon)$. In the implementation the nodal
entropy variables are computed once per residual evaluation, and the inverse Hessian action is evaluated analytically. Interpolation of the nonlinear entropy map can
produce derivative jumps even when the underlying exact solution is
smooth.

\begin{remark}[Ingredients of the entropy balance]
Collocation gives the chain rule~\eqref{eq:entropychainrule}, the
entropy-conservative split form gives convective cancellation, and the
entropy-variable penalty gives nonnegative dissipation. On domains with
physical boundaries, the balance also contains the boundary entropy flux
and the entropy change induced by strong boundary projections. Relaxation Runge--Kutta
methods offer a further route to fully discrete entropy
control~\cite{Ranocha2020}.
\end{remark}

\section{The subcycled step on the AV patch}\label{app:subcycling}
This appendix details the subcycling of Section~\ref{sec:viscredesign} on quadrilaterals. With $r_B$ the rate of
Section~\ref{sec:viscredesign} over the edges of the AV patch $B$, the nodes of $B$ take $q$ forward Euler substeps of length
$\tau=\Delta t/(2q)\leq0.45/r_B$ from $U^n$ to $t^n+\Delta t/2$ and $q$ more to $t^n+\Delta t$,
with all other nodes held at $U^n$. The other nodes take the three SSP Runge--Kutta stages and
see on $B$ the patch values at the matching stage times, $t^n+\Delta t$ in the first and third
stage and $t^n+\Delta t/2$ in the second. A substep only needs the residual on $B$; it is
assembled on the elements, faces and sub-edges it depends on and is bitwise equal to the
corresponding entries of the full assembly. Replacing the Runge--Kutta values $U_i^{\rm RK}$ on $B$ by
the subcycled values $U_i^{\rm sub}$ changes the global integrals by $\Delta_B=\sum_{i\in B}M_i(U_i^{\rm sub}-U_i^{\rm RK})$, where
$U_i^{\rm RK}$ is computed with the same stage residuals. The nodal values outside $B$ on the elements
that touch $B$, except at boundary nodes, are all shifted by $-\Delta_B/M_G$, with $M_G$ the sum of
their lumped masses. Boundary nodes are left out because the boundary projection would remove part of
the shift there. The step therefore changes the global integrals exactly as a Runge--Kutta step does. Positivity is checked
after every substep on $B$, after every stage elsewhere and in the final state, and a failure
rejects the step as before. The shift is part of this subcycled step and, like the substeps, occurs only where the viscosity is augmented.

\section{Chebyshev iteration for the consistent mass matrix}\label{app:chebyshev}
On triangles, each explicit stage solves $MX=B$ for the stage derivative, with one column of $B$
and of $X$ per Euler component. The iterates $X_k$ have the same four columns, which are iterated
together with the same coefficients, starting from $X_0=0$ at every stage. Let $D=\operatorname{diag}(M)$.

\paragraph{Spectral bounds}
On an affine triangle $K$ the element mass matrix is a multiple of the reference mass matrix
$\hat M$, so $D_K^{-1/2}M_KD_K^{-1/2}=\hat D^{-1/2}\hat M\hat D^{-1/2}$ with $D_K=\operatorname{diag}(M_K)$
and $\hat D=\operatorname{diag}(\hat M)$. Let $\hat\lambda_{\min}$ and $\hat\lambda_{\max}$ be the extremal eigenvalues of this
matrix. Since $M=\sum_KM_K$ and $D=\sum_KD_K$ after assembly,
\[
 \hat\lambda_{\min}\,v^\top Dv\leq v^\top Mv\leq\hat\lambda_{\max}\,v^\top Dv\qquad\text{for all }v,
\]
so the spectrum of $D^{-1}M$ lies in $[\hat\lambda_{\min},\hat\lambda_{\max}]$ on every mesh~\cite{Wathen1987}.
The Euler calculations use $\lambda_{\min}=0.999\,\hat\lambda_{\min}$ and $\lambda_{\max}=1.001\,\hat\lambda_{\max}$,
computed once per degree. For $P_1$, $P_2$ and $P_3$ the ratio $\hat\lambda_{\max}/\hat\lambda_{\min}$ is
$4.00$, $5.25$ and $7.01$. The solver comparison of Table~\ref{tab:mass} instead uses Lanczos
estimates of the extremal eigenvalues of $D^{-1/2}MD^{-1/2}$ for the assembled matrix (ARPACK through
SciPy, relative tolerance $10^{-5}$), with $\lambda_{\min}$ reduced and $\lambda_{\max}$ increased by $0.5\%$.

\paragraph{Iteration count}
With
\[
 \theta=\tfrac12(\lambda_{\max}+\lambda_{\min}),\qquad \delta=\tfrac12(\lambda_{\max}-\lambda_{\min}),\qquad
 \sigma_1=\frac{\theta}{\delta},
\]
\[
 \kappa=\frac{\lambda_{\max}}{\lambda_{\min}},\qquad
 \sigma=\frac{\sqrt\kappa+1}{\sqrt\kappa-1},
\]
the number of iterations for a tolerance $\varepsilon$ is
\[
 n=\left\lceil\frac{\operatorname{arcosh}(1/\varepsilon)}{\ln\sigma}\right\rceil .
\]
Since $\operatorname{arcosh}\sigma_1=\ln\sigma$, this is the smallest $n$ with $T_n(\sigma_1)\geq1/\varepsilon$, where $T_n$ is
the Chebyshev polynomial of degree $n$. The Euler calculations use $\varepsilon=10^{-12}$, which gives
$n=26$, $31$ and $36$ for $P_1$, $P_2$ and $P_3$; Table~\ref{tab:mass} uses $\varepsilon=10^{-11}$, which with
its bounds gives $n=24$, $28$ and $33$.

\paragraph{Recurrence}
Set $\rho_0=1/\sigma_1$ and
\[
 X_1=d_1=\theta^{-1}D^{-1}B .
\]
For $k=1,\dots,n-1$,
\begin{align*}
 \rho_k&=\frac{1}{2\sigma_1-\rho_{k-1}},\\
 d_{k+1}&=\rho_k\rho_{k-1}\,d_k+\frac{2\rho_k}{\delta}\,D^{-1}\bigl(B-MX_k\bigr),\\
 X_{k+1}&=X_k+d_{k+1},
\end{align*}
and $X_n$ is returned. This is the Chebyshev semi-iteration~\cite{GolubVarga1961} for the Jacobi-preconditioned system: since $X_0=0$,
\[
 M^{-1}B-X_n=\frac{T_n\bigl((\theta I-D^{-1}M)/\delta\bigr)}{T_n(\sigma_1)}\,M^{-1}B ,
\]
so the error is reduced by at least the factor $1/T_n(\sigma_1)\leq\varepsilon$ in the norm induced by $M$.
The $n$ iterations use $n-1$ products with $M$ and no inner products.

\paragraph{Implementation}
Iteration $k$ is a single parallel pass over the rows. Row $i$ reads row $i$ of $M$ in compressed
sparse row storage, the entries of $X_k$ it couples to, $(d_k)_i$, $B_i$ and $1/D_{ii}$. It writes
$(d_{k+1})_i$ in place and $(X_{k+1})_i$ into a second array. The two solution arrays exchange roles
after each pass, and the parity of $n$ determines which of them receives $X_1$, so that $X_n$ ends in
the output array without a copy. The rows are split into equal contiguous blocks, one per thread,
and the only synchronisation is the barrier at the end of each pass.